\documentclass[11pt]{amsart}
\usepackage[a4paper,margin=28mm]{geometry}
\usepackage{amsmath,amssymb,amsthm,mathtools}
\usepackage[T1]{fontenc}
\usepackage{lmodern,microtype}
\usepackage{enumitem}
\usepackage[colorlinks=true,linkcolor=blue,citecolor=blue,urlcolor=blue]{hyperref}
\numberwithin{equation}{section}
\newtheorem{theorem}{Theorem}[section]
\newtheorem{proposition}[theorem]{Proposition}
\newtheorem{lemma}[theorem]{Lemma}
\newtheorem{corollary}[theorem]{Corollary}
\theoremstyle{remark}
\newtheorem{remark}[theorem]{Remark}
\newcommand{\R}{\mathbb R}
\newcommand{\T}{\mathbb T}
\newcommand{\A}{\mathcal A}
\newcommand{\D}{\mathcal D}

\newcommand{\N}{\mathcal N}
\newcommand{\dd}{\,\mathrm d}
\newcommand{\eps}{\varepsilon}
\DeclareMathOperator{\Div}{div}
\DeclareMathOperator{\Ker}{ker}
\DeclareMathOperator{\Ran}{Ran}
\DeclareMathOperator{\spanop}{span}

\newcommand{\norm}[1]{\left\lVert#1\right\rVert}
\newcommand{\abs}[1]{\left\lvert#1\right\rvert}
\allowdisplaybreaks[2]
\makeatletter
\renewcommand{\subsection}{\@startsection{subsection}{2}%
  \z@{.5\linespacing\@plus.7\linespacing}{.3\linespacing}%
  {\normalfont\bfseries}}
\makeatother

\title[Quasilinear overdetermined problems on cylinders] {Bifurcation of quasilinear overdetermined problems from cylinders}

\author{Yuanyuan Lian}
\address{(Y.~Lian)
  Departamento de Geometr\'{i}a y Topolog\'{i}a, IMAG, Universidad de Granada, Campus Fuentenueva, 18071 Granada, Spain}
\email{lianyuanyuan.hthk@gmail.com; yuanyuanlian@correo.ugr.es}

\subjclass[2020]{35B32, 35N25, 35J62, 35J93}

\keywords{Overdetermined problem, cylindrical domain, Dirichlet-to-Neumann map, Neumann-to-Dirichlet map, local bifurcation}

\begin{document}

\begin{abstract}
We prove two local bifurcation theorems for quasilinear overdetermined problems on cylinders, prescribing either the boundary value or the normal derivative. Under ellipticity assumptions on the flux and monotonicity assumptions on the reaction term, we construct noncylindrical periodic domains bifurcating from cylinders of arbitrary radius in dimensions two and higher. For the same radial solution, the two boundary formulations have a common first critical period, determined by a monotone radial spectral function. Applications include capillary and spacelike mean curvature equations, semilinear equations, and nonlinear diffusion.
\end{abstract}

\maketitle

\section{Introduction and main results}\label{sec:introduction}

In this paper,  we study the bifurcation of positive bounded solutions to the following class of quasilinear overdetermined problems in divergence form on periodic perturbations $\Omega$ of an infinite cylinder:
\begin{equation}\label{eq:problem}
 \begin{cases}
 \Div\A(\nabla u)=F(u)&\text{in }\Omega,\\
 u=c&\text{on }\partial\Omega,\\
 \partial_\nu u=\kappa&\text{on }\partial\Omega,
 \end{cases}
\end{equation}
where $\A(\xi)=\rho(\abs{\xi}^2)\xi$, $\nu$ denotes the outward unit normal to $\partial \Omega$, and $c,\kappa>0$ are constants. Starting from radial solutions on straight cylinders, we use the axial period as a bifurcation parameter to construct noncylindrical domains carrying solutions of \eqref{eq:problem}.

Let $g(t)=t\rho(t^2)$ for $t\geq0$. Then the interior equation in \eqref{eq:problem} can be written as
\begin{equation*}
   -\Div\left(g(\abs{\nabla u})\frac{\nabla u}{\abs{\nabla u}}\right)=f(u), \qquad f=-F,
\end{equation*}
where the flux at zero is defined by continuity. Cao, Wei and Zhan \cite{CWZ} established rigidity results for overdetermined problems of this form on bounded domains. Our concern is the existence of noncylindrical domains in the unbounded setting.

The classical Serrin problem prescribes zero Dirichlet data for a positive solution of $-\Delta u=f(u)$ and requires its outward normal derivative to be constant. Serrin's symmetry theorem \cite{Serrin} shows that, in the classical bounded domain setting, the domain must be a ball. The Berestycki-Caffarelli-Nirenberg (BCN) conjecture \cite{BCN} extended the rigidity problem to unbounded domains. For a smooth unbounded domain with connected complement, it predicted that a bounded positive solution of the semilinear problem with zero Dirichlet data and constant normal derivative, for $f$ Lipschitz, could exist only in a half-space, a generalized cylinder, or the exterior of a ball or a generalized cylinder. Sicbaldi \cite{Sicbaldi} disproved this conjecture in dimensions $n\geq 3$ by constructing noncylindrical periodic perturbations of straight cylinders. Similar bifurcations on cylindrical domains were developed by Fall, Minlend and Weth \cite{FMW} for the torsion problem and by Ruiz, Sicbaldi and Wu \cite{RSW} for general semilinear equations.

A Neumann-to-Dirichlet construction is particularly natural for capillary problems with prescribed contact angle. In a gravitational field, the equilibrium height of a liquid surface satisfies, after normalization,
\begin{equation*}
  \Div\left(\frac{\nabla u}{\sqrt{1+\abs{\nabla u}^2}}\right)=\beta u,
 \qquad \beta>0.
\end{equation*}
At the vertical wall, the contact-angle condition is $\partial_\nu u/\sqrt{1+\abs{\nabla u}^2}=\cos\theta$, where $0<\theta<\pi/2$ is the contact angle. If the boundary height is also constant, the tangential gradient vanishes, and this condition reduces to $\partial_\nu u=\cot\theta>0$. Thus the overdetermined problem fixes the normal derivative while allowing the common boundary height to be determined by the solution. One can therefore solve an auxiliary Neumann problem and seek domains on which its Dirichlet trace is constant. Lian and Sicbaldi \cite{LS} used this approach to obtain bifurcation from an infinite strip.

The choice between the two constructions also depends on the solvability of the auxiliary boundary value problem. For example, on a smooth bounded domain, the Neumann problem
\begin{equation*}
  \begin{cases}
 \Delta u+1=0 &\text{in }\Omega,\\
 \partial_\nu u=-\kappa &\text{on }\partial\Omega,
 \end{cases}
\end{equation*}
where $\kappa>0$, requires, by the divergence theorem,
\begin{equation*}
  \kappa \abs{\partial\Omega}=\abs{\Omega}.
\end{equation*}
Even when this compatibility condition holds, the solution is determined only up to an additive constant. The corresponding zero-Dirichlet problem has a unique solution on every smooth bounded domain. Thus invertibility of a Dirichlet problem does not imply invertibility of its Neumann counterpart. In the present
work, the positive lower bound on $F'$ makes both linearized problems invertible on a periodic cell and permits local construction of both auxiliary solution maps.

%The two boundary operators also have different analytic structures. At a radial state, the linearization of our Dirichlet-to-Neumann operator is a first-order boundary operator from the space of even, zero-mean $C^{2,\alpha}$ functions to the corresponding $C^{1,\alpha}$ space. The Neumann-to-Dirichlet linearization is a positive multiple of the identity plus a compact operator on the same $C^{2,\alpha}$ space. The two arguments therefore use different mapping properties and Fredholm constructions, although the linearized equation is the same at the matched radial solution.

The two formulations have different linearized structures. At a radial solution, the Dirichlet-to-Neumann linearization is an elliptic boundary operator of order one, whereas the Neumann-to-Dirichlet linearization is a positive multiple of the identity plus a compact operator. These structures yield the Fredholm property of index zero needed for bifurcation.

In this paper, we develop both constructions for \eqref{eq:problem}, with the following distinct constraints:
\begin{equation}\label{eq:two-constraints}
 \begin{array}{lll}
 \text{(D)}& c=c_0\text{ is prescribed},&\kappa\text{ is unknown};\\
 \text{(N)}& \kappa=\kappa_0\text{ is prescribed},&c\text{ is unknown}.
 \end{array}
\end{equation}
We prove separate bifurcation theorems using a Dirichlet-to-Neumann operator for (D) and a Neumann-to-Dirichlet operator for (N), and compare their radial profiles, linearizations and nonlinear branches. The radial boundary conditions differ. When the data select the same radial state, the two linearizations have the same kernel and critical period, but this correspondence does not in general
identify the nonlinear branches.

Our analysis uses the following structural assumptions:
\begin{enumerate}[label=(H\arabic*),leftmargin=*]
\item\label{hyp:flux}
 $\rho\in C^\infty([0,\infty))$ and
 \begin{equation}\label{eq:rho}
 \rho(t)>0,\qquad \rho(t)+2t\rho'(t)>0\quad(t\geq0).
 \end{equation}
Equivalently, the inequalities in \eqref{eq:rho} read
 \begin{equation*}
   \frac{g(t)}{t}>0\quad(t>0),\qquad g'(t)>0\quad(t\geq0).
 \end{equation*}
\item\label{hyp:reaction}
 $F\in C^\infty([0,\infty))$, $F(0)=0$, and there is $\mu>0$
 such that $F'(u)\geq\mu$ for every $u\geq0$.
\end{enumerate}
Smoothness on a closed half-line is understood by smooth extension across its endpoint. The eigenvalues of
\begin{equation*}
  D\A(\xi)=\rho(\abs{\xi}^2)I
                     +2\rho'(\abs{\xi}^2)\xi\otimes\xi
\end{equation*}
are $\rho(\abs{\xi}^2)+2\abs{\xi}^2 \rho'(\abs{\xi}^2)$ (i.e., $g'(\abs{\xi})$) in the direction of $\xi\ne0$ and $\rho(\abs{\xi}^2)$ (i.e., $g(\abs{\xi})/\abs{\xi}$) in the orthogonal directions. At $\xi=0$, $D\A(0)=\rho(0)I$. Assumption \ref{hyp:flux} therefore gives uniform ellipticity on every bounded set of gradients. No uniform lower bound at infinity is imposed, so the Euclidean mean curvature flux is included. The lower bound in \ref{hyp:reaction} both supplies a radial profile for every prescribed radius and slope and makes the linearized Neumann problem invertible.

Under \ref{hyp:flux}-\ref{hyp:reaction}, every positive radial state gives rise to a simple bifurcation in the symmetry class specified below, in every transverse dimension and for every cylinder radius. Either boundary datum may be fixed. The simple kernel and transversality follow from the radial spectral analysis; they are not additional hypotheses.

\begin{remark}[Comparison of structural assumptions]
For Serrin's problem on bounded domains, Cao, Wei and Zhan \cite[Section 1.2, assumption $(\mathcal A)$]{CWZ} require $g$ to be continuous and strictly increasing with $g(0)=0$. They allow $f$ to be the sum of a continuous function and a function of bounded variation. With $g(s)=s\rho(s^2)$ and $f=-F$, our assumptions \ref{hyp:flux}-\ref{hyp:reaction} imply these conditions and give $g'(s)>0$ and $f'(u)\leq-\mu$ for all $s,u\geq0$.

Caffarelli, Garofalo and Seg\`ala \cite[Section 1]{CGS} study gradient bounds for entire solutions under growth and ellipticity conditions of $p$-Laplacian or mean curvature type. Assumption \ref{hyp:flux} prescribes no growth rate at infinity, but ellipticity at zero gradient excludes the $p$-Laplacian for $p\neq 2$. Writing $W$ for the potential in their equation (1.1), we identify
$\Phi'=\rho$ and $W'=F$. Their examples include nonnegative potentials with several isolated zeros. Here, by \ref{hyp:reaction}, the potential $W(u)=\int_0^u F(t)\dd t$ satisfies $W''(u)\geq\mu$ and $W(u)\geq\mu u^2/2$ for $u\geq0$, so its only zero on this half-line is $0$.
\end{remark}

Let $m\geq1$ denote the dimension of the cross-section of the cylinder (called transverse dimension), so that the ambient space is $\mathbb R^{m+1}$. Fix $R>0$ and set $\T=\R/\mathbb Z$. For $T>0$ and a sufficiently small function $v$, define
\begin{equation}\label{eq:domain}
 \Omega_{v,T}
 =\{(x,z)\in\R^m\times\R:\ \abs{x}<R+v(z/T)\}.
\end{equation}
Here $v$ is $1$-periodic, so the radius $R+v(z/T)$ is $T$-periodic in $z$. We use the space
\begin{equation}\label{eq:X}
 X=\left\{v\in C^{2,\alpha}(\T):
 v(-s)=v(s),\quad\int_0^1v(s)\dd s=0\right\},
 \qquad 0<\alpha<1.
\end{equation}
We impose evenness to eliminate the sine mode associated with translations along the cylinder axis. The zero-mean condition ensures that the average radius remains equal to $R$. For $m>1$, the volume over one period may vary even when $T$ is fixed. All solutions constructed below are radially symmetric in the transverse variables $x\in \R^m$. For $m=1$, this means that they are even in $x$.

We first consider formulation (D). Let $I_R=(0,c_R^*)$ be the range of positive boundary heights admitting a regular radial Dirichlet solution, as characterized in Proposition \ref{prop:radial-dirichlet}. Here $c_R^*\in(0,\infty]$ depends on $m,R,g,F$. If $g(t)\to\infty$ as $t\to\infty$, then $c_R^*=\infty$. If the flux $\mathcal A$ is bounded, as in the case of the Euclidean mean curvature operator, then $c_R^*$ may be finite.

\begin{theorem}[Prescribed boundary value]\label{thm:dirichlet}
Assume \ref{hyp:flux}-\ref{hyp:reaction}, and fix $m\geq1$, $R>0$ and $c_0\in I_R$. There is a unique positive smooth radial profile $U_D$ satisfying
\begin{equation}\label{eq:base-D}
\begin{cases}
(r^{m-1}g(U_D'))'=r^{m-1}F(U_D),&\\
U_D'(0)=0,\qquad U_D(R)=c_0.&
\end{cases}
\end{equation}
The radial profile satisfies $U_D'(r)>0$ for $0<r\leq R$.
There exist $T_*^D>0$, $\eps_0>0$ and a smooth curve
\begin{equation*}
  (-\eps_0,\eps_0)\ni\eps
 \longmapsto(v^D_\eps,T^D_\eps,\kappa^D_\eps)
       \in X\times(0,\infty)\times(0,\infty)
\end{equation*}
with the following properties.
\begin{enumerate}[label=\textup{(\roman*)},leftmargin=*]
\item The domain $\Omega^D_\eps=\Omega_{v^D_\eps,T^D_\eps}$ admits a positive bounded solution $u^D_\eps$ of
\begin{equation}\label{eq:dirichlet-branch}
 \begin{cases}
 \Div\A(\nabla u^D_\eps)=F(u^D_\eps)&\text{in }\Omega^D_\eps,\\
 u^D_\eps=c_0&\text{on }\partial\Omega^D_\eps,\\
 \partial_\nu u^D_\eps=\kappa^D_\eps
       &\text{on }\partial\Omega^D_\eps.
 \end{cases}
\end{equation}
The solution is radially symmetric in $x$, even and $T^D_\eps$-periodic in $z$. Its pullback to a fixed period cell depends smoothly on $\eps$ in $C^{2,\alpha}$.
\item The parametrization satisfies
\begin{align}
 &v^D_0=0,\qquad T^D_0=T_*^D,\qquad
       \kappa^D_0=U_D'(R),\label{eq:branch0-D}\\
 &2\int_0^1v^D_\eps(s)\cos(2\pi s)\dd s=\eps,\label{eq:amplitude-D}\\
 &v^D_\eps=\eps\cos(2\pi s)+O(\eps^2)
       \quad\text{in }C^{2,\alpha}(\T),\label{eq:leading-D}\\
 &T^D_\eps=T_*^D+O(\eps^2),\qquad
       \kappa^D_\eps=U_D'(R)+O(\eps^2).\label{eq:secondorder-D}
\end{align}
\item For $\eps\ne0$, $\Omega^D_\eps$ is noncylindrical. Every zero of the Dirichlet-to-Neumann map $G_D$ near $(0,T_*^D)$ in $X\times(0,\infty)$ lies on the trivial branch or on this curve.
\end{enumerate}
\end{theorem}

We next consider formulation (N).

\begin{theorem}[Prescribed normal derivative]
\label{thm:main}\label{thm:neumann}
Assume \ref{hyp:flux}-\ref{hyp:reaction}. For every $m\geq1$, $R>0$ and $\kappa_0>0$, there is a unique positive smooth radial profile $U_N$ satisfying
\begin{equation}\label{eq:base}
 \begin{cases}
  (r^{m-1}g(U_N'))'=r^{m-1}F(U_N),& \\
  U_N'(0)=0,\qquad U_N'(R)=\kappa_0. &
 \end{cases}
\end{equation}
There exist $T_*^N>0$, $\eps_0>0$ and a smooth curve
\begin{equation*}
  (-\eps_0,\eps_0)\ni\eps
 \longmapsto(v^N_\eps,T^N_\eps,c^N_\eps)
       \in X\times(0,\infty)\times(0,\infty)
\end{equation*}
with the following properties.
\begin{enumerate}[label=\textup{(\roman*)},leftmargin=*]
\item The domain $\Omega^N_\eps=\Omega_{v^N_\eps,T^N_\eps}$ admits a positive bounded solution $u^N_\eps$ of
\begin{equation}\label{eq:neumann-branch}
 \begin{cases}
 \Div\A(\nabla u^N_\eps)=F(u^N_\eps)&\text{in }\Omega^N_\eps,\\
 \partial_\nu u^N_\eps=\kappa_0
       &\text{on }\partial\Omega^N_\eps,\\
 u^N_\eps=c^N_\eps&\text{on }\partial\Omega^N_\eps.
 \end{cases}
\end{equation}
The solution is radially symmetric in $x$, even and $T^N_\eps$-periodic in $z$. Its pullback to a fixed period cell depends smoothly on $\eps$ in $C^{2,\alpha}$.
\item The parametrization satisfies
\begin{align}
 &v^N_0=0,\qquad T^N_0=T_*^N,\qquad
       c^N_0=U_N(R),\label{eq:branch0}\\
 &2\int_0^1v^N_\eps(s)\cos(2\pi s)\dd s=\eps,\label{eq:amplitude}\\
 &v^N_\eps=\eps\cos(2\pi s)+O(\eps^2)
       \quad\text{in }C^{2,\alpha}(\T),\label{eq:leading}\\
 &T^N_\eps=T_*^N+O(\eps^2),\qquad
       c^N_\eps=U_N(R)+O(\eps^2).\label{eq:secondorder}
\end{align}
\item For $\eps\ne0$, $\Omega^N_\eps$ is noncylindrical. Every zero of the Neumann-to-Dirichlet map $G_N$ near $(0,T_*^N)$ in $X\times(0,\infty)$ lies on the trivial branch or on this curve.
\end{enumerate}
\end{theorem}

\begin{remark}
Suppose that a positive, nonconstant, increasing radial solution $U$ on $[0,R]$ is known a priori to exist. Retain \ref{hyp:flux}. In place of \ref{hyp:reaction}, assume only that $F$ is smooth on an open interval containing $U([0,R])$ and that
\begin{equation}\label{weaker}
 q(r):=F'(U(r))\geq0\quad(0\leq r\leq R),
 \qquad q\not\equiv0.
\end{equation}
Under these assumptions, the local bifurcation conclusions of Theorems \ref{thm:dirichlet} and \ref{thm:neumann} remain valid with prescribed boundary data $c_0=U(R)$ and $\kappa_0=U'(R)$, respectively.

Indeed, the linearized Neumann problem remains coercive. By Poincar\'e's inequality, the gradient term controls functions up to an additive constant, while the nonnegativity of $q$ and the condition $q\not\equiv0$ exclude nonzero constants from the kernel.

We next verify that the strict inequalities required in the spectral analysis are preserved. First, we have
$F(U(0))>0$. Indeed, if $F(U(0))<0$, then \eqref{eq:radial-center-expansion} gives $U''(0)<0$, contradicting the monotonicity of $U$ near the origin. If $F(U(0))=0$, uniqueness of the regular radial initial-value problem implies that $U$ is constant. Since $q\geq0$ and $U$ is increasing, $F(U(r))\geq F(U(0))>0$ on $[0,R]$. The estimates in \eqref{eq:radial-flux-bounds}-\eqref{eq:radial-convexity}
therefore give $U'(R)>0$ and $U''(R)>0$.

Let $\kappa=U'(R)$, $B=U''(R)$ and $d(\lambda)=h_\lambda'(R)$, where $h_\lambda$ solves \eqref{eq:h}. The arguments in Lemmas \ref{lem:d} and \ref{lem:zero} still give
\begin{equation*}
 0<d(0)<\frac{B}{\kappa},\qquad d'(\lambda)>0\quad(\lambda\geq0),
 \qquad \lim_{\lambda\to\infty}d(\lambda)=\infty.
\end{equation*}
In particular, $h_0'$ may vanish near the origin, but integrating \eqref{eq:h} at $\lambda=0$ gives $h_0'(R)>0$ because $h_0>0$ and $q\geq0$ is not identically zero. These estimates suffice for local bifurcation from $U$.

This observation concerns only local bifurcation from the given radial solution $U$. No global existence result for radial solutions with arbitrary radii and prescribed boundary data is asserted under the weaker assumptions.
\end{remark}

The Euclidean mean curvature equation is an immediate application.

\begin{corollary}[Euclidean mean curvature]\label{cor:capillary}
Let $\beta>0$ and $\delta\geq0$. For every $m\geq1$, $R>0$ and $\kappa_0>0$, there is a branch of noncylindrical domains carrying positive bounded periodic solutions of
\begin{equation*}
  \begin{cases}
 \displaystyle
 \Div\left(\frac{\nabla u^N_\eps}
                 {\sqrt{1+\abs{\nabla u^N_\eps}^2}}\right)
       =\beta u^N_\eps+\delta(u^N_\eps)^3
       &\text{in }\Omega^N_\eps,\\[4pt]
 \partial_\nu u^N_\eps=\kappa_0
       &\text{on }\partial\Omega^N_\eps,\\
 u^N_\eps=c^N_\eps&\text{on }\partial\Omega^N_\eps.
 \end{cases}
\end{equation*}
The branch satisfies all conclusions of Theorem \ref{thm:neumann}.
\end{corollary}
\begin{proof}
Take $\rho(t)=(1+t)^{-1/2}$ and $F(u)=\beta u+\delta u^3$. Then $\rho(t)+2t\rho'(t)=(1+t)^{-3/2}>0$ and $F'\geq \beta$. The conclusion follows from Theorem \ref{thm:neumann}.
\end{proof}

For the same mean curvature equation, Theorem \ref{thm:dirichlet} also yields a bifurcating branch for every prescribed boundary height $c_0\in I_R$.

\medskip

We now relate problems (D) and (N) for the general equation \eqref{eq:problem} under \ref{hyp:flux}-\ref{hyp:reaction}. On the straight cylinder, the positive radial solutions can be parametrized either by their boundary height or by their boundary slope. For $\kappa>0$, let
\begin{equation*}
   C_R(\kappa):=U_N(R;\kappa).
\end{equation*}
As shown in Section \ref{sec:radial-profile}, the map $C_R:(0,\infty)\to I_R$ is a smooth, strictly increasing bijection, and
\begin{equation}\label{eq:matched-radial-states}
 c_0=C_R(\kappa)
 \quad\Longleftrightarrow\quad
 U_D(\cdot;c_0)=U_N(\cdot;\kappa).
\end{equation}
Thus, whenever $c_0=C_R(\kappa)$, the two problems share the same radial solution and the same critical period, so that $\kappa_0^D=\kappa$ and $T_*^D=T_*^N$. This agreement at the bifurcation point does not imply that the two nonlinear branches coincide.

\medskip

To prove the two bifurcation theorems, we introduce two nonlinear boundary maps. Removing the mean from the normal derivative of the auxiliary Dirichlet solution gives
\begin{equation*}
  G_D:\mathcal U_D\subset X\times(0,\infty)\longrightarrow Y,
\end{equation*}
where
\begin{equation}\label{eq:Y}
 Y=\left\{v\in C^{1,\alpha}(\T):
 v(-s)=v(s),\quad\int_0^1v(s)\dd s=0\right\},
 \qquad 0<\alpha<1.
\end{equation}
Removing the mean from the auxiliary Neumann solution's Dirichlet trace gives
\begin{equation*}
  G_N:\mathcal U_N\subset X\times(0,\infty)\longrightarrow X.
\end{equation*}
Here $\mathcal U_i$ is a neighborhood of $(0,T_*^i)$ for $i=D,N$. We apply the Crandall-Rabinowitz theorem \cite{CR} separately to these maps.

For either radial state $U$, set $\kappa=U'(R)$ and define
\begin{equation}\label{eq:coefficients}
 p=U',\qquad a=g'(p),\qquad b=\frac{g(p)}p,\qquad
 q=F'(U),\qquad B=U''(R),
\end{equation}
with $a(0)=b(0)=g'(0)$. For $\lambda\geq0$, let $h_\lambda$ solve
\begin{equation}\label{eq:h}
 \begin{cases}
 (r^{m-1}a h_\lambda')'-r^{m-1}(q+\lambda b)h_\lambda=0,&\\
 h_\lambda'(0)=0,\qquad h_\lambda(R)=1,&
 \end{cases}
\end{equation}
and put $d(\lambda)=h_\lambda'(R)$. We prove that
\begin{equation}\label{eq:critical-intro}
 d(\lambda)=\frac{B}{\kappa}
 \quad\text{has exactly one solution }\lambda=\lambda_*>0.
\end{equation}
The unique positive critical angular frequency is $\sqrt{\lambda_*}$, so the first critical period is $T_*=2\pi/\sqrt{\lambda_*}$. Taking $U=U_D$ or $U=U_N$ gives $T_*^D$ or $T_*^N$, respectively. The inequality $d'(\lambda)>0$ gives transversality for both maps, with opposite crossing signs. For each integer $j\geq2$, the local branch at $jT_*$ is obtained by repeating the basic periodic solution $j$ times over the longer period.

The paper is organized as follows. Section \ref{sec:radial-profile} constructs the two radial profiles from a common initial-value equation and their respective boundary conditions. Section \ref{sec:map} defines the Dirichlet-to-Neumann and Neumann-to-Dirichlet maps in separate constructions on the same reference domain. Section \ref{sec:shape} calculates their shape derivatives, and Section \ref{sec:spectrum} establishes the shared radial spectral properties. In Section \ref{sec:bifurcation}, the two main theorems
are proved separately. Section \ref{sec:examples} gives applications to specific equations.

\section{Radial solutions of the Dirichlet and Neumann problems}
\label{sec:radial-profile}

In this section, we use a shooting method to construct radial solutions of the Dirichlet and Neumann problems. We also characterize the admissible Dirichlet boundary values and establish their correspondence with the Neumann data.

For a solution independent of the axial variable $z\in \R$ and radially symmetric in $x \in \R^m$, we write $u(x,z)=U(r)$, where $r=|x|$.
For $r>0$, let $e_r=x/r\in\R^m$. Then
\begin{equation*}
  \nabla u=(U'(r)e_r,0),\qquad
  \A(\nabla u)=(g(U'(r))e_r,0),
 \qquad
 g(s)=s\rho(s^2),\quad s\in\mathbb R.
\end{equation*}
The equation thus reduces to
\begin{equation}\label{eq:radial-equation}
 \bigl(r^{m-1}g(U')\bigr)'=r^{m-1}F(U),
 \qquad 0<r<R.
\end{equation}
The two boundary value problems impose, respectively,
\begin{equation}\label{eq:radial-boundary-problems}
 \begin{aligned}
 (D_R)&:\quad U_D'(0)=0,\qquad U_D(R)=c_0,\\
 (N_R)&:\quad U_N'(0)=0,\qquad U_N'(R)=\kappa_0.
 \end{aligned}
\end{equation}
Regularity at the origin requires $U'(0)=0$. We use a shooting argument to determine the center value $U(0)$ so that the boundary condition at $r=R$ is satisfied.

\subsection{The common regular initial-value problem}

We call $U$ regular on $[0,L]$ if $x\mapsto U(|x|)$ is smooth on $\overline{B_L^m}$. By \ref{hyp:flux}, $g'>0$, so $g$ has a smooth odd inverse $\gamma:(-g_\infty,g_\infty)\to\mathbb R$, where
\begin{equation*}
  g_\infty:=\lim_{s\to+\infty}g(s)\in(0,\infty].
\end{equation*}

\begin{lemma}[Regular shooting solutions]\label{lem:radial-shooting}
Assume \ref{hyp:flux}-\ref{hyp:reaction} and fix $m\geq1$. For every $A>0$, the initial conditions $U(0)=A$, $U'(0)=0$ determine a unique solution $U_A$ of \eqref{eq:radial-equation} on a maximal interval $[0,T_A)$, where $T_A\in(0,\infty]$. The solution is regular on every $[0,L]$ with $L<T_A$; if $T_A<\infty$, it cannot be extended as a regular solution beyond $r=T_A$. Writing $J_A=g(U_A')$, the following properties hold.
\begin{enumerate}[label=\textup{(\roman*)},leftmargin=*]
\item $U_A>0$ on $[0,T_A)$, $U_A'>0$ on $(0,T_A)$, and
      $U_A''>0$ on $[0,T_A)$.
\item For every $A_0>0$ and $0<L<T_{A_0}$, there is a neighborhood $\mathcal V$ of $A_0$ such that $T_A>L$ for $A\in\mathcal V$ and
      \begin{equation*}
        \mathcal V\ni A\longmapsto U_A|_{[0,L]}
            \in C^k([0,L])
      \end{equation*}
      is smooth for every integer $k\geq0$. Moreover,
      \begin{equation*}
       V_A:=\partial_AU_A\geq1\quad(0\leq r<T_A),\qquad
       W_A:=\partial_AJ_A>0\quad(0<r<T_A).
      \end{equation*}
\item For every finite $L>0$, there is $A_L>0$ such that $T_A>L$ whenever $0<A<A_L$, and $U_A\to0$ in $C^k([0,L])$ as $A\to 0^+$ for every integer $k\geq0$.
\end{enumerate}
\end{lemma}

\begin{proof}
Integrating the radial equation \eqref{eq:radial-equation} from the center gives
\begin{equation}\label{eq:radial-volterra}
\begin{split}
 J(r)&=r\int_0^1\tau^{m-1}F(U(r\tau))\dd\tau,\\
 U(r)&=A+\int_0^r\gamma(J(t))\dd t,
\end{split}
\end{equation}
where $\gamma=g^{-1}$.
The integration constant vanishes by $U'(0)=0$ and regularity.
Fix $0<\eta<A$ and define
\begin{equation*}
  \mathcal B_{\eta,\delta}
 :=
 \left\{
 U\in C_{\mathrm{even}}([-\delta,\delta]):
 \|U-A\|_\infty\le\eta
 \right\}.
\end{equation*}
For each $U\in\mathcal B_{\eta,\delta}$, let $J_U$ be given by the first identity in \eqref{eq:radial-volterra}. Using the second identity of \eqref{eq:radial-volterra}, we define
\begin{equation*}
   (\Phi U)(r):=A+\int_0^r\gamma(J_U(t))\,dt.
\end{equation*}
Since $F$ and $F'$ are bounded on $[A-\eta,A+\eta]$ (by \ref{hyp:reaction}), the mean value theorem gives
\begin{equation*}
 |J_U(t)|\leq C|t|,\qquad
 |J_U(t)-J_V(t)|\leq C|t|\|U-V\|_\infty.
\end{equation*}
For sufficiently small $\delta$, both $J_U(t)$ and $J_V(t)$ belong to a fixed compact subinterval of $(-g_\infty,g_\infty)$, on which $\gamma'$ is bounded. Since $\gamma(0)=0$, another application of the mean value theorem yields
\begin{equation*}
 |\gamma(J_U(t))|\leq C|t|,\qquad
 |\gamma(J_U(t))-\gamma(J_V(t))|
 \leq C|t|\|U-V\|_\infty.
\end{equation*}
Integrating these inequalities and taking the supremum over $|r|\leq\delta$, we obtain
\begin{equation*}
 \|\Phi U-A\|_\infty\leq C\delta^2,
 \qquad
 \|\Phi U-\Phi V\|_\infty
 \leq C\delta^2\|U-V\|_\infty,
\end{equation*}
where $C$ is independent of $U$, $V$ and sufficiently small $\delta$.
For even $U$, the first identity in \eqref{eq:radial-volterra} shows
that $J_U$ is odd. Since $\gamma$ is odd, $\gamma\circ J_U$ is odd,
so $\Phi U$ is even. Choosing $\delta$ so that $C\delta^2\le\eta$
and $C\delta^2<1$, we conclude that $\Phi$ maps
$\mathcal B_{\eta,\delta}$ into itself and is a contraction. The Banach fixed-point theorem therefore yields a unique fixed point of $\Phi$ in $\mathcal B_{\eta,\delta}$.

The fixed point is smooth: if $U\in C^j$, the first integral identity in \eqref{eq:radial-volterra} gives $J\in C^j$ and the second gives $U\in C^{j+1}$. The construction makes $U$ even and $J$ odd, so $x\mapsto U(\abs{x})$ is smooth at the center. Thus, $U(r)=U(0)+O(r^2)=A+O(r^2)$. Since $F$ is smooth (see \ref{hyp:reaction}), for $0\leq \tau \leq 1$,
\begin{equation*}
  F(U(\tau r))=F(A)+O(r^2).
\end{equation*}
In addition, by $g(s)=s\rho(s^2)$, $g(s)=\rho(0)s+O(s^3)$. Then,
\begin{equation*}
  \gamma(j)=\frac{j}{\rho(0)}+O(j^3).
\end{equation*}
Substituting these expansions into \eqref{eq:radial-volterra} gives
\begin{equation}\label{eq:radial-center-expansion}
\begin{split}
 J(r)&=\frac{F(A)}m r+O(r^3),\\
 U(r)&=A+\frac{F(A)}{2m\rho(0)}r^2+O(r^4).
\end{split}
\end{equation}
For $r>0$, the radial equation \eqref{eq:radial-equation} is equivalent to the first-order system
\begin{equation}\label{eq:radial-shooting-system}
 U'=\gamma(J),\qquad
 J'=F(U)-\frac{m-1}{r}J.
\end{equation}
The right-hand side is smooth for $r>0$, $U>0$, and $|J|<g_\infty$. Hence, by the standard continuation theorem for ordinary differential equations, the local solution constructed above extends uniquely to a maximal interval $[0,T_A)$, where $T_A\in(0,\infty]$.

Since $F(A)>0$, the first integral identity in \eqref{eq:radial-volterra} gives $J(r)>0$ for all sufficiently small $r>0$. Hence $U'(r)=\gamma(J(r))>0$ near zero. These inequalities persist: while $U\geq A$, the integral for $J$ is positive. Monotonicity of $F$ then yields
\begin{equation}\label{eq:radial-flux-bounds}
 \frac{rF(A)}m\leq J(r)
 =r^{1-m}\int_0^r t^{m-1}F(U(t))\dd t
 \leq\frac{rF(U(r))}m.
\end{equation}
Consequently,
\begin{equation}\label{eq:radial-convexity}
 J'(r)\geq\frac{F(U(r))}m>0,\qquad
 U''(r)=\frac{J'(r)}{g'(U'(r))}>0\quad(r>0).
\end{equation}
At zero, \eqref{eq:radial-center-expansion} gives $U''(0)=F(A)/(m\rho(0))>0$, proving \textup{(i)}.

\medskip

Fix $A_0>0$ and $0<L<T_{A_0}$. On a common ball of even continuous functions on $[-\delta,\delta]$, with $0<\delta<L$, the integral map $\Phi$ is smooth in $(A,U)$ and uniformly contractive for $A$ near $A_0$. The implicit function theorem gives smooth dependence of $U_A$ on $A$ in $C^0$. The integral identities \eqref{eq:radial-volterra} then give, by induction, smooth dependence in $C^k$ for every $k\geq0$. Starting at $r=\delta$, smooth dependence for \eqref{eq:radial-shooting-system} ensures that $T_A>L$ for nearby $A$ and that $A\mapsto U_A|_{[0,L]}$ is smooth in $C^k([0,L])$.

Differentiating the second identity in \eqref{eq:radial-volterra} with respect to $A$ gives
\begin{equation*}
   V_A(r)=1+\int_0^r\gamma'(J_A(t))W_A(t)\dd t.
\end{equation*}
Hence,
\begin{equation*}
  V_A'(r)=\gamma'(J_A(r))W_A(r),
 \qquad V_A(0)=1.
\end{equation*}
Similarly, differentiating the first identity in \eqref{eq:radial-volterra} with respect to $A$ and making the change of variables $t=r\tau$, we obtain, for $r>0$,
\begin{equation*}
 \begin{aligned}
 W_A(r)
 &=r\int_0^1\tau^{m-1}
 F'(U_A(r\tau))V_A(r\tau)\dd\tau\\
 &=r^{1-m}\int_0^r t^{m-1}
 F'(U_A(t))V_A(t)\dd t,
 \end{aligned}
\end{equation*}
with $W_A(0)=0$. If $V_A$ had a first zero $r_*>0$, then $F'>0$ and $\gamma'>0$ would give $W_A>0$ and $V_A'>0$ on $(0,r_*)$. Hence $V_A(r_*)\geq1$, a contradiction. Thus $V_A>0$
throughout $[0,T_A)$, and the same identities yield $V_A\geq1$ on $[0,T_A)$ and $W_A>0$ on $(0,T_A)$. This proves \textup{(ii)}.

\medskip

For \textup{(iii)}, fix $L>0$, $\delta_0>0$, and $0<J_0<g_\infty$. Choose $C_F,C_\gamma>0$ such that
\begin{equation*}
  F(u)\leq C_Fu\quad(0\leq u\leq\delta_0),\qquad
 \gamma(J)\leq C_\gamma J\quad(0\leq J\leq J_0).
\end{equation*}
While these thresholds are respected, \eqref{eq:radial-flux-bounds} gives
\begin{equation*}
 J(r)\leq\frac{C_F}{m}rU(r),\qquad
 U'(r)\leq\frac{C_FC_\gamma}{m}rU(r).
\end{equation*}
Hence
\begin{equation}\label{eq:radial-small-center-bound}
 U(r)\leq Ae^{Cr^2},\qquad
 J(r)\leq\frac{C_F}{m}rAe^{Cr^2},\qquad
 C=\frac{C_FC_\gamma}{2m}.
\end{equation}
Choose $A_L>0$ such that
\begin{equation*}
 A_Le^{CL^2}<\delta_0,\qquad \frac{C_F}{m}LA_Le^{CL^2}<J_0.
\end{equation*}
For $0<A<A_L$, if either threshold were first reached at $r_*\leq L$, then  \eqref{eq:radial-small-center-bound} would give $U_A(r_*)<\delta_0$ and $J_A(r_*)<J_0$, a contradiction. Thus the estimates hold for $0\leq r<\min\{T_A,L\}$. Together with $U_A\geq A>0$, they keep $(U_A,J_A)$ in a compact subset of $(0,\infty)\times(-g_\infty,g_\infty)$. Continuation by  \eqref{eq:radial-shooting-system} therefore gives $T_A>L$.

The estimates imply $U_A,J_A\to0$ uniformly on $[0,L]$ as $A\to 0^+$. If $U_A\to0$ in $C^j([0,L])$, the first identity in \eqref{eq:radial-volterra} gives $J_A\to0$ in $C^j([0,L])$, and $U_A'=\gamma(J_A)$ then gives $U_A\to0$ in $C^{j+1}([0,L])$; here we use $F(0)=\gamma(0)=0$ and the smoothness of $F$ and $\gamma$. Induction proves \textup{(iii)}.
\end{proof}

\subsection{The radial Dirichlet problem: prescribed height}

For a prescribed height $c>0$, consider
\begin{equation}\label{eq:radial-dirichlet}
 \begin{cases}
 (r^{m-1}g(U_D'))'=r^{m-1}F(U_D),&0<r<R,\\
 U_D'(0)=0,\qquad U_D(R)=c.
 \end{cases}
\end{equation}
Using the maximal radii in Lemma \ref{lem:radial-shooting}, set
\begin{equation}\label{eq:dirichlet-shooting-interval}
 \mathcal S_R=\{A>0:T_A>R\},\qquad
 \mathcal H_R(A)=U_A(R)\quad(A\in\mathcal S_R),
\end{equation}
where $A$, $T_A$ and $U_A$ are as in Lemma \ref{lem:radial-shooting}.

\begin{proposition}[The Dirichlet radial profile]
\label{prop:radial-dirichlet}
Assume \ref{hyp:flux}-\ref{hyp:reaction} and fix $m\geq1$, $R>0$.
\begin{enumerate}[label=\textup{(\roman*)},leftmargin=*]
\item There is $A_R^*\in(0,\infty]$ such that
      $\mathcal S_R=(0,A_R^*)$. The map $\mathcal H_R$ is
      smooth and strictly increasing, with range
      $I_R=(0,c_R^*)$, where
      \begin{equation}\label{eq:admissible-height}
       c_R^*=\lim_{A\uparrow A_R^*}\mathcal H_R(A)
              \in(0,\infty].
      \end{equation}
\item Problem \eqref{eq:radial-dirichlet} has a positive
      regular solution if and only if $c\in I_R$. This
      solution $U_D(\cdot;c)$ is unique and satisfies
      \begin{equation*}
       U_D'(r)>0\quad(0<r\leq R),\qquad
       U_D''(r)>0\quad(0\leq r\leq R).
      \end{equation*}
      The map $c\mapsto U_D(\cdot;c)$ is smooth from $I_R$ into $C^k([0,R])$ for every integer $k\geq0$.
\item A sufficient condition for $c\in I_R$ is
      \begin{equation}\label{eq:height-sufficient}
       \frac{RF(c)}m<g_\infty.
      \end{equation}
      In particular, $I_R=(0,\infty)$ if $g_\infty=\infty$.
\end{enumerate}
\end{proposition}

\begin{proof}
Lemma \ref{lem:radial-shooting} shows that $\mathcal S_R$ is open and contains all sufficiently small $A>0$. It also gives
\begin{equation*}
\lim_{A\to0^+}\mathcal H_R(A)=0.
\end{equation*}
Let $0<A_1<A_2$ with $A_2\in\mathcal S_R$. On any initial interval where $U_{A_1}<U_{A_2}$, the first identity in \eqref{eq:radial-volterra} gives $J_{A_1}<J_{A_2}$ for $r>0$, and hence
\begin{equation*}
  (U_{A_2}-U_{A_1})'=\gamma(J_{A_2}(r))-\gamma(J_{A_1}(r))>0.
\end{equation*}
%Since the initial difference is $A_2-A_1>0$, it cannot first reach zero. Thus both inequalities hold at all positive radii in the common interval of existence.
Integrating from $0$ to $r$ gives
\begin{equation*}
  U_{A_2}(r)-U_{A_1}(r)\geq A_2-A_1>0.
\end{equation*}
By continuity, the two solutions therefore remain strictly ordered throughout their common interval of existence. In particular, for $0\leq r<\min\{T_{A_1},R\}$,
\begin{equation*}
  A_1\leq U_{A_1}(r)\leq U_{A_2}(R),\qquad
  0\leq J_{A_1}(r)\leq J_{A_2}(R)<g_\infty.
\end{equation*}
These bounds and the continuation of \eqref{eq:radial-shooting-system} imply $T_{A_1}>R$. Hence $A_1\in\mathcal S_R$. Consequently, $\mathcal S_R=(0,A_R^*)$, where $A_R^*:=\sup\mathcal S_R\in(0,\infty]$. Moreover, $\mathcal H_R$ is smooth and
\begin{equation*}
   \mathcal H_R'(A)=V_A(R)\geq1.
\end{equation*}
Its endpoint limits give $\mathcal H_R(\mathcal S_R)=(0,c_R^*)$, proving \textup{(i)}.

For $c\in I_R$, let $A(c)=\mathcal H_R^{-1}(c)$. Then $U_D(\cdot;c)=U_{A(c)}$ solves \eqref{eq:radial-dirichlet}. Conversely, every positive regular solution agrees with its shooting solution, whose center value belongs to $\mathcal S_R$. Thus its height must belong to $I_R$, and injectivity of $\mathcal H_R$ gives uniqueness. Lemma \ref{lem:radial-shooting} and the inverse function theorem give the
remaining assertions in \textup{(ii)}.

To prove \textup{(iii)}, suppose \eqref{eq:height-sufficient} holds but $c\geq c_R^*$. Then $A_R^*\leq c_R^*\leq c<\infty$ because $U_A(R)\geq A$. For every $0<A<A_R^*$ and $0\leq r\leq R$,
\begin{equation*}
 0<U_A(r)\leq c,\qquad
 0\leq J_A(r)\leq\frac{rF(c)}m
                  \leq\frac{RF(c)}m<g_\infty.
\end{equation*}
Lemma \ref{lem:radial-shooting} gives a local solution $U_{A_R^*}$ with center value $A_R^*$. By continuous dependence on $A$, this solution satisfies the above bounds for $0\leq r<\min\{T_{A_R^*},R\}$. By the continuation of \eqref{eq:radial-shooting-system}, we have $T_{A_R^*}>R$, so $A_R^*\in\mathcal S_R$, a contradiction. If $g_\infty=\infty$, the sufficient condition holds for every finite $c>0$.
\end{proof}

\subsection{The radial Neumann problem: prescribed slope}

For $R,\kappa>0$, consider
\begin{equation}\label{eq:radial-profile}
 \begin{cases}
 (r^{m-1}g(U_N'))'=r^{m-1}F(U_N),&0<r<R,\\
 U_N'(0)=0,\qquad U_N'(R)=\kappa.
 \end{cases}
\end{equation}

\begin{proposition}[The Neumann radial profile]
\label{prop:radial-profile}
Assume \ref{hyp:flux}-\ref{hyp:reaction}. For every $m\geq1$ and $R,\kappa>0$, problem \eqref{eq:radial-profile} has a unique positive regular solution $U=U_N(\cdot;\kappa)$, with
\begin{equation}\label{eq:radial-monotonicity}
 U'(r)>0\quad(0<r\leq R),\qquad
 U''(r)>0\quad(0\leq r\leq R).
\end{equation}
For fixed $m,g,F$, the map $(R,\kappa)\mapsto U(R\,\cdot)$ is smooth from $(0,\infty)^2$ into $C^k([0,1])$ for every integer $k\geq0$.
\end{proposition}

\begin{proof}
Let $r_\kappa(A)$ be the first radius at which $J_A=g(\kappa)$. Before that radius, $0\leq U_A'\leq\kappa$. Then,
\begin{equation*}
 A\leq U_A(r)=A+\int_0^r U_A'(t)\,dt \leq A+\kappa r,\qquad
 0\leq J_A\leq g(\kappa)<g_\infty.
\end{equation*}
These bounds permit continuation up to the first arrival, including when $g_\infty<\infty$. The lower bound in \eqref{eq:radial-flux-bounds} forces arrival in finite time:
\begin{equation}\label{eq:radial-hitting-bound}
 0<r_\kappa(A)\leq\frac{m g(\kappa)}{F(A)}.
\end{equation}
Since $J_A'>0$ and $W_A=\partial_AJ_A>0$, the implicit function theorem applied to $J_A(r_\kappa(A))=g(\kappa)$ gives
\begin{equation}\label{eq:radial-hitting-derivative}
 r_\kappa'(A)
 =-\frac{W_A(r_\kappa(A))}{J_A'(r_\kappa(A))}<0.
\end{equation}
The bound \eqref{eq:radial-hitting-bound} and $F(A)\geq\mu A$ give $r_\kappa(A)\to0$ as $A\to\infty$. Conversely, Lemma \ref{lem:radial-shooting} gives $J_A\to0$ on each fixed $[0,L]$ as $A\to 0^+$, so $r_\kappa(A)>L$ for small $A$. Thus $r_\kappa(A)\to\infty$ as $A\to 0^+$.

Thus $r_\kappa:(0,\infty)\to(0,\infty)$ is a smooth strictly decreasing bijection. Hence there is a unique $A>0$ such that $r_\kappa(A)=R$, and $U_N:=U_A$ is the required solution. Its monotonicity and convexity follow from Lemma \ref{lem:radial-shooting}. Any positive regular solution has a center value satisfying the same equation $r_\kappa(A)=R$, so uniqueness follows from the uniqueness of the initial-value problem.

Finally, since $\partial_AJ_A(R)=W_A(R)>0$, the implicit function theorem applied to $J_A(R)=g(\kappa)$ gives a smooth function $A=A(R,\kappa)$. The smooth dependence established in Lemma \ref{lem:radial-shooting} then shows that $(R,\kappa)\mapsto U_{A(R,\kappa)}(R\,\cdot)$ is smooth into $C^k([0,1])$ for every integer $k\geq0$.
\end{proof}

\subsection{Matching the two radial boundary problems}

Fix $R>0$. To determine when the Dirichlet and Neumann problems yield the same radial profile, we associate to each prescribed slope $\kappa>0$ the boundary height of the corresponding Neumann solution,
\begin{equation}\label{eq:radial-data-map}
  C_R(\kappa):=U_N(R;\kappa).
\end{equation}
By Proposition \ref{prop:radial-profile}, $C_R$ is smooth. To compute its derivative, let $A=A(\kappa):=U_N(0;\kappa)$ be the center value of the Neumann profile. Since $U_N(\cdot;\kappa)=U_{A(\kappa)}$, we have
\begin{equation*}
  J_{A(\kappa)}(R)=g(\kappa),\qquad
  C_R(\kappa)=\mathcal H_R(A(\kappa)).
\end{equation*}
Differentiating both identities with respect to $\kappa$ gives
\begin{equation*}
  W_A(R)A'(\kappa)=g'(\kappa),\qquad
  C_R'(\kappa)=V_A(R)A'(\kappa).
\end{equation*}
Since $g'(\kappa)>0$, $V_A(R)\geq1$ and $W_A(R)>0$, we obtain
\begin{equation}\label{eq:radial-data-derivative}
 A'(\kappa)=\frac{g'(\kappa)}{W_A(R)}>0,\qquad
 C_R'(\kappa)=\frac{g'(\kappa)V_A(R)}{W_A(R)}>0.
\end{equation}
The Neumann profile solves the Dirichlet problem with height $C_R(\kappa)$, so $C_R(\kappa)\in I_R$ by Proposition \ref{prop:radial-dirichlet}. Conversely, for any $c\in I_R$, set $\kappa=U_D'(R;c)>0$. By uniqueness for the Neumann problem, $U_D(\cdot;c)=U_N(\cdot;\kappa)$, and hence $C_R(\kappa)=c$. Thus $C_R$ is a smooth, strictly increasing bijection from $(0,\infty)$ onto $I_R$, and uniqueness for the Dirichlet problem gives
\begin{equation}\label{eq:radial-matching}
  U_D(\cdot;c)=U_N(\cdot;\kappa)
 \quad\Longleftrightarrow\quad c=C_R(\kappa).
\end{equation}
Each radial profile $U$ defines a solution $u(x,z)=U(|x|)$ on the straight cylinder for every period $T>0$. By \eqref{eq:radial-matching}, the two trivial branches coincide precisely when $c=C_R(\kappa)$.

\begin{remark}[A finite height range for mean curvature]
\label{rem:dirichlet-height-range}
For $g(s)=s/\sqrt{1+s^2}$, the Dirichlet height interval is finite, although every finite positive Neumann slope is admissible. To see this, put $A=U(0)$, $c=U(R)$, $\kappa=U'(R)$ and define
\begin{equation*}
   H(s)=\int_0^s t g'(t)\dd t
   =1-\frac1{\sqrt{1+s^2}},\qquad
 \Phi(u)=\int_0^u F(t)\dd t.
\end{equation*}
By \eqref{eq:radial-convexity},
\begin{equation*}
 H(\kappa)=\int_0^R U'J'\dd r
 \geq\frac{\Phi(c)-\Phi(A)}m
 \geq\frac{\mu}{2m}(c^2-A^2).
\end{equation*}
Also, \eqref{eq:radial-flux-bounds} gives $R\mu A/m\leq g(\kappa)<1$. Since $H(\kappa)<1$,
\begin{equation*}
 c^2<\frac{m^2}{\mu^2R^2}+\frac{2m}{\mu},\qquad
 c_R^*\leq
 \sqrt{\frac{m^2}{\mu^2R^2}+\frac{2m}{\mu}}<\infty.
\end{equation*}
This bounds the endpoint without identifying it. The condition $RF(c)<m$ is sufficient for admissibility by
\eqref{eq:height-sufficient}.
\end{remark}

\section{Construction of the nonlinear boundary operators}\label{sec:map}

In this section, we solve the auxiliary Dirichlet and Neumann problems on a fixed periodic cell and use their solutions to define two smooth boundary operators. The zeros of these operators correspond to solutions of the respective overdetermined problems.

Fix $R>0$. In (D), we prescribe $c_0\in I_R$ and take
$U=U_D(\cdot;c_0)$ from Proposition~\ref{prop:radial-dirichlet}.
In (N), we prescribe $\kappa_0>0$ and take
$U=U_N(\cdot;\kappa_0)$ from Proposition~\ref{prop:radial-profile}.
By \eqref{eq:radial-matching}, the two profiles coincide precisely
when $c_0=C_R(\kappa_0)$. In either case, we write $\kappa=U'(R)$,
so $\kappa=\kappa_0$ in (N).
In both constructions, $T$ is the bifurcation parameter.

\subsection{The equation on a fixed periodic cell}

We transfer the equation to the fixed domain $\D_R=B_R^m\times\T$, where $\T=\R/\mathbb Z$. For $v\in X$ with $R+v>0$, set $\vartheta_v(s)=1+v(s)/R$ and define the change of variables
\begin{equation}\label{eq:pullback}
 (x,z)=\Theta_{v,T}(y,s)=(\vartheta_v(s)y,Ts).
\end{equation}
Here $s$ is taken modulo $1$ and $z$ modulo $T$. Thus $\Theta_{v,T}$ is a diffeomorphism from $\D_R$ onto $\Omega_{v,T}$ with axial points $z$ and $z+T$ identified. It maps the fixed boundary $\abs y=R$ to $\abs x=R+v(s)$.
The Jacobian matrix is
\begin{equation*}
   Q_{v,T}=D\Theta_{v,T}
   =\begin{pmatrix}
      \vartheta_v I_m&\vartheta_v' y\\
      0&T
     \end{pmatrix}.
\end{equation*}
Its determinant and the inverse matrix are
\begin{equation*}
 J_{v,T}=\det Q_{v,T}=T\vartheta_v^m, \qquad
 Q_{v,T}^{-1}=
\begin{pmatrix}
\dfrac1{\vartheta_v}I_m&
-\dfrac{\vartheta_v'}{T\vartheta_v}y\\[3mm]
0&\dfrac1T
\end{pmatrix}.
\end{equation*}

For a $T$-periodic function $u$ on $\Omega_{v,T}$, define $\phi=u\circ\Theta_{v,T}$ on $\D_R$. The chain rule gives
\begin{equation*}
 \nabla_y\phi=\vartheta_v(\nabla_xu)\circ\Theta_{v,T},
 \qquad
 \phi_s=\vartheta_v' y\cdot
              \bigl((\nabla_xu)\circ\Theta_{v,T}\bigr)
              +T(\partial_zu)\circ\Theta_{v,T}.
\end{equation*}
Solving these identities for the derivatives of $u$ yields
\begin{equation}\label{eq:transformed-gradient}
 (\nabla_{x,z}u)\circ\Theta_{v,T}
 =\left(\frac{\nabla_y\phi}{\vartheta_v},
 \frac1T\left(\phi_s-\frac{\vartheta_v'}{\vartheta_v}
                    y\cdot\nabla_y\phi\right)\right)
 =Q_{v,T}^{-t}\nabla_{y,s}\phi
 =:P_{v,T}\phi,
\end{equation}
where $Q_{v,T}^{-t}$ is the transpose of $Q_{v,T}^{-1}$.
By recalling $\mathcal A(\xi)=\rho(|\xi|^2)\xi$, $\xi\in\mathbb R^{m+1}$, we have
\begin{equation*}
\begin{aligned}
\big(\A(\nabla_{x,z}u)\big)
\circ\Theta_{v,T}
=&\big(\rho(|\nabla_{x,z}u|^2)
\nabla_{x,z}u\big)\circ\Theta_{v,T}\\
=&\rho\left(
\left|(\nabla_{x,z}u)\circ\Theta_{v,T}\right|^2
\right)
\big((\nabla_{x,z}u)\circ\Theta_{v,T}\big)
=\A(P_{v,T}\phi).
\end{aligned}
\end{equation*}
Recall that for any $C^1$ vector field $\mathbf B$ on $\Omega_{v,T}$, the change-of-variables formula for the divergence (Piola identity) reads
\begin{equation*}
  (\Div_{x,z}\mathbf B)\circ\Theta_{v,T}
 =\frac{1}{J_{v,T}}\Div_{y,s}\left(
 J_{v,T}Q_{v,T}^{-1}
 (\mathbf B\circ\Theta_{v,T})\right).
\end{equation*}
Applying this identity to $\mathbf B=\A(\nabla_{x,z}u)$ and using $F(u)\circ\Theta_{v,T}=F(\phi)$, we obtain the equivalent equation $\mathcal P(v,T,\phi)=0$ in $\D_R$, where
\begin{equation}\label{eq:transformed-interior}
 \mathcal P(v,T,\phi)
 =\frac{1}{J_{v,T}}\Div_{y,s}
 \left(J_{v,T}Q_{v,T}^{-1}\A(P_{v,T}\phi)\right)-F(\phi).
\end{equation}
The boundary of $\Omega_{v,T}$ is
\begin{equation*}
  \partial\Omega_{v,T}
=\left\{(x,z):|x|=R+v(z/T)\right\}.
\end{equation*}
Then the outward unit normal is
\begin{equation*}
\nu_{v,T}
=\frac{\left(x/|x|,-T^{-1} v'(z/T)\right)}{\sqrt{1+T^{-2}v'(z/T)^2}}.
\end{equation*}
Let $y=R\omega$ with $|\omega|=1$. Then $x=\vartheta_v(s)R\omega=(R+v(s))\omega$. Thus,
\begin{equation*}
 \nu_{v,T}
 =\frac{(\omega,-T^{-1}v'(s))}
        {\sqrt{1+T^{-2}v'(s)^2}}.
\end{equation*}
In addition, on the fixed boundary $y=R\omega$, we have
\begin{equation*}
  \omega\cdot\nabla_y\phi=\phi_r,\qquad
 y\cdot\nabla_y\phi=R\phi_r.
\end{equation*}
Taking the scalar product of $\nu_{v,T}$ with the transformed gradient in \eqref{eq:transformed-gradient} and using $R\vartheta_v'=v'$, we obtain
\begin{equation}\label{eq:transformed-normal}
\begin{aligned}
 \mathcal B(v,T,\phi)
 &:=(\partial_{\nu_{v,T}}u)\circ\Theta_{v,T}\\
 &=\frac{1}{\sqrt{1+T^{-2}v'^2}}
 \left[
 \frac{\phi_r}{\vartheta_v}
 -T^{-2}v'\left(
 \phi_s-\frac{R\vartheta_v'}{\vartheta_v}\phi_r
 \right)
 \right]\\
 &=\frac{\sqrt{1+T^{-2}v'^2}}{\vartheta_v}\phi_r
 -\frac{T^{-2}v'}{\sqrt{1+T^{-2}v'^2}}\phi_s
 \qquad\text{on }r=R.
\end{aligned}
\end{equation}

Let $E\subset C^{2,\alpha}(\overline{\D_R})$ be the space of functions that are radially symmetric in $y$ and even in $s$. Their boundary traces depend only on $s$ and are even; when $m=1$, the traces at $y=R$ and $y=-R$ agree. We write $C^{j,\alpha}_{\mathrm{sym}}$ for the corresponding spaces on $\overline{\D_R}$ or $\partial\D_R$, without imposing a zero-mean condition.

We use the spaces $X$ and $Y$ defined in \eqref{eq:X} and \eqref{eq:Y}, respectively. To remove the mean of a boundary function, we use the projection
\begin{equation}\label{eq:boundary-projection}
 \Pi\zeta=\zeta-\int_0^1\zeta(s)\dd s.
\end{equation}
This projection has a graph-independent target and satisfies $\Pi\zeta=0$ if and only if $\zeta$ is constant.

\subsection{The common linear elliptic problem}

Fix $T>0$ and set $v=0$. Then $J_{0,T}=T$ and
\begin{equation*}
 Q_{0,T}^{-1}=Q_{0,T}^{-t}=
 \begin{pmatrix}
 I_m&0\\
 0&T^{-1}
 \end{pmatrix},
 \qquad
 P_{0,T}\phi=Q_{0,T}^{-t}\nabla_{y,s}\phi.
\end{equation*}
Since $J_{0,T}$ is constant, \eqref{eq:transformed-interior} reduces to
\begin{equation*}
  \mathcal P(0,T,\phi)
 =\Div_{y,s}\left(
 Q_{0,T}^{-1}\A\bigl(Q_{0,T}^{-t}\nabla_{y,s}\phi\bigr)
 \right)-F(\phi).
\end{equation*}
To linearize at $U$, take $\phi_\eps=U+\eps\psi$ with $\psi\in E$. Since $U$ is independent of $s$, we have
\begin{equation*}
   P_{0,T}\phi_\eps
 =(\nabla_y U,0)+\eps Q_{0,T}^{-t}\nabla_{y,s}\psi.
\end{equation*}
The chain rule gives
\begin{equation*}
  \begin{aligned}
 \left.\frac{\mathrm d}{\mathrm d\eps}
 \A(P_{0,T}\phi_\eps)\right|_{\eps=0}
 &=D\A(\nabla_y U,0)\,Q_{0,T}^{-t}\nabla_{y,s}\psi,\\
 \left.\frac{\mathrm d}{\mathrm d\eps}
 F(\phi_\eps)\right|_{\eps=0}
 &=F'(U)\psi.
 \end{aligned}
\end{equation*}
Setting
\begin{equation*}
   M_T:=Q_{0,T}^{-1}D\A(\nabla_y U,0)\,Q_{0,T}^{-t},
 \qquad q:=F'(U),
\end{equation*}
we obtain
\begin{equation*}
 \begin{aligned}
 L_T\psi:=D_\phi\mathcal P(0,T,U)[\psi]
 &=\left.\frac{\mathrm d}{\mathrm d\eps}
       \mathcal P(0,T,\phi_\eps)\right|_{\eps=0}\\
 &=\Div_{y,s}(M_T\nabla_{y,s}\psi)-q\psi.
 \end{aligned}
\end{equation*}
For $r=\abs y>0$, we have $\nabla_y U=p e_r$, where $p=U'(r)$ and $e_r=y/r$. Recall from \eqref{eq:coefficients} that $b=\rho(p^2)$ and $a-b=2p^2\rho'(p^2)$. Using
\begin{equation*}
   D\A(\xi)=\rho(\abs{\xi}^2)I_{m+1}
          +2\rho'(\abs{\xi}^2)\xi\otimes\xi,
\end{equation*}
we find that
\begin{equation*}
  D\A(p e_r,0)=
 \begin{pmatrix}
 bI_m+(a-b)e_r\otimes e_r&0\\
 0&b
 \end{pmatrix}.
\end{equation*}
Multiplication by $Q_{0,T}^{-1}$ on the left and $Q_{0,T}^{-t}$ on the right scales the last row and the last column, respectively, by $T^{-1}$. Hence
\begin{equation}\label{eq:MT}
 M_T=
 \begin{pmatrix}
 bI_m+(a-b)e_r\otimes e_r&0\\
 0&T^{-2}b
 \end{pmatrix}.
\end{equation}
The upper left block can also be written as $bI_m+2\rho'(\abs{\nabla_yU}^2)\nabla_yU\otimes\nabla_yU$, so $M_T$ extends smoothly through $y=0$. Since $U'$ is increasing and $U'(R)=\kappa$, we have
\begin{equation*}
   0\leq U'(r)\leq\kappa,\qquad 0\leq r\leq R.
\end{equation*}
By \ref{hyp:flux} and compactness, there exists a constant $\lambda_\kappa>0$ such that
\begin{equation*}
 a(r),b(r)\geq\lambda_\kappa
 \qquad\text{for all }r\in[0,R].
\end{equation*}
Consequently, $M_T$ is uniformly positive definite on $\overline{\D_R}$ for each fixed $T>0$.

Moreover, for each $T_0>0$, continuity ensures that
\begin{equation*}
  \norm{P_{v,T}\phi}_{\infty}\leq\kappa+1
\end{equation*}
in a sufficiently small neighborhood of $(0,T_0,U)$ in $X\times(0,\infty)\times E$. Since $Q_{v,T}$ and its inverse remain uniformly bounded in this neighborhood, \ref{hyp:flux} guarantees that $D_\phi\mathcal P(v,T,\phi)$ remains uniformly elliptic.

For functions that are radially symmetric in $y$, write $\psi=\psi(r,s)$, where $r=|y|$. Since
\begin{equation*}
   \nabla_y\psi=\psi_r e_r,\qquad
 (e_r\otimes e_r)e_r=e_r,
\end{equation*}
we obtain
\begin{equation*}
   M_T\nabla_{y,s}\psi
 =
 \begin{pmatrix}
 bI_m+(a-b)e_r\otimes e_r&0\\
 0&T^{-2}b
 \end{pmatrix}
 \begin{pmatrix}
 \psi_r e_r\\
 \psi_s
 \end{pmatrix}
 =
 \begin{pmatrix}
 a\psi_r e_r\\
 T^{-2}b\psi_s
 \end{pmatrix}.
\end{equation*}
Recalling the radial divergence formula
\begin{equation*}
   \Div_y(h(r)e_r)
 =h'(r)+\frac{m-1}{r}h(r)
 =\frac{1}{r^{m-1}}(r^{m-1}h(r))',
\end{equation*}
and using the fact that $b$ depends only on $r$, we obtain
\begin{equation}\label{eq:comparison-linear-equation}
 \begin{aligned}
 L_T\psi
 &=\Div_y(a\psi_r e_r)
   +T^{-2}\partial_s(b\psi_s)-q\psi\\
 &=\frac{1}{r^{m-1}}(r^{m-1}a\psi_r)_r
   +T^{-2}b\psi_{ss}-q\psi,
   \qquad 0<r<R.
 \end{aligned}
\end{equation}

On $\partial\D_R$, write $\nu_y=(y/R,0)$ for the outward unit normal; for functions radial in $y$, $\partial_{\nu_y}\psi=\psi_r$.

\begin{proposition}[Linear solvability]\label{prop:auxiliary}
For every $T>0$, the Dirichlet operator
\begin{equation}\label{eq:linear-dirichlet}
 \psi\longmapsto(L_T\psi,\psi|_{\partial\D_R})
\end{equation}
is an isomorphism from $E$ onto $C^{0,\alpha}_{\rm sym}(\overline{\D_R})
 \times C^{2,\alpha}_{\rm sym}(\partial\D_R)$.
The Neumann operator
\begin{equation}\label{eq:linear-neumann}
 \psi\longmapsto(L_T\psi,\partial_{\nu_y}\psi)
\end{equation}
is an isomorphism from $E$ onto $C^{0,\alpha}_{\rm sym}(\overline{\D_R})
 \times C^{1,\alpha}_{\rm sym}(\partial\D_R)$.
\end{proposition}

\begin{proof}
We first consider the Dirichlet problem
\begin{equation*}
 \begin{cases}
 L_T\psi=f\quad &\text{in }\D_R,\\
 \psi=g\quad &\text{on }\partial\D_R.
 \end{cases}
\end{equation*}
Choose an extension $G\in C^{2,\alpha}(\overline{\D_R})$ with $G|_{\partial\D_R}=g$. Then
\begin{equation*}
  L_TG=\Div_{y,s}(M_T\nabla_{y,s}G)-qG
       \in C^{0,\alpha}(\overline{\D_R}).
\end{equation*}
Writing $\psi=G+w$ reduces the problem to $L_Tw=f-L_TG$ with zero boundary trace.
Define the symmetric bilinear form
\begin{equation*}
 \mathcal E_T(w,\zeta)
 =\int_{\D_R}
      \bigl(M_T\nabla w\cdot\nabla\zeta+qw\zeta\bigr)
      \dd y\dd s.
\end{equation*}
It is continuous and coercive on $H^1(\D_R)$, by the boundedness and uniform ellipticity of $M_T$ and $q\geq\mu>0$. Integration by parts gives
\begin{equation*}
   \mathcal E_T(w,\zeta)
 =-\int_{\D_R}(f-L_TG)\zeta\dd y\dd s
 \qquad(\zeta\in H^1_0(\D_R)).
\end{equation*}
Lax-Milgram on $H^1_0(\D_R)$ gives a unique $w$, hence a unique weak solution $\psi=G+w$ of the Dirichlet problem.

We next consider the Neumann problem
\begin{equation*}
 \begin{cases}
 L_T\psi=f\quad &\text{in }\D_R,\\
\partial_{\nu_y}\psi=h\quad &\text{on }\partial \D_R.
 \end{cases}
\end{equation*}
Since \(M_T\nu_y=a(R)\nu_y\) on the boundary, we have
\begin{equation*}
  (M_T\nabla\psi)\cdot\nu_y
=a(R)\partial_{\nu_y}\psi=a(R)h.
\end{equation*}
Integration by parts therefore gives
\begin{equation*}
   \mathcal E_T(\psi,\zeta)
 =-\int_{\D_R}f\zeta\dd y\dd s
   +a(R)\int_{\partial\D_R}h\zeta\dd S
 \qquad(\zeta\in H^1(\D_R)).
\end{equation*}
Lax-Milgram on $H^1(\D_R)$ gives a unique weak solution; no compatibility condition is needed because $q\geq\mu>0$.

In both cases, elliptic boundary regularity and Schauder estimates \cite{GT}, together with uniqueness, yield $C^{2,\alpha}$ solutions and bounded inverses in the stated spaces. For symmetric data, rotations and reflections in $y$ and the reflection $s\mapsto-s$ preserve each problem. Uniqueness therefore makes the solution radially symmetric in $y$ and even in $s$.
\end{proof}

\subsection{The Dirichlet-to-Neumann construction}

Fix $c_0\in I_R$, $U=U_D(\cdot;c_0)$, and $\kappa=U'(R)$.

\begin{proposition}[The auxiliary Dirichlet problem]\label{prop:dirichlet}
For every $T_0>0$, there is a neighborhood $\mathcal U_D$ of $(0,T_0)$ in $X\times(0,\infty)$ such that, for $(v,T)\in\mathcal U_D$, the problem
\begin{equation}\label{eq:dirichlet}
 \begin{cases}
 \Div\A(\nabla u^D_{v,T})=F(u^D_{v,T})
        &\text{in }\Omega_{v,T},\\
 u^D_{v,T}=c_0&\text{on }\partial\Omega_{v,T},
 \end{cases}
\end{equation}
has a unique solution \(u^D_{v,T}\) whose pullback
\begin{equation*}
  \phi^D_{v,T}=u^D_{v,T}\circ\Theta_{v,T}
\end{equation*}
belongs to $E$ and is sufficiently close to $U$ in the $C^{2,\alpha}$ norm. Moreover, $\phi^D_{v,T}$ is positive, the map
\begin{equation*}
  \mathcal U_D\ni(v,T)\longmapsto\phi^D_{v,T}\in E
\end{equation*}
is smooth, and $\phi^D_{0,T}=U$.
\end{proposition}

\begin{proof}
Let $\mathcal V$ be a sufficiently small neighborhood of $(0,T_0,U)$ in $X\times(0,\infty)\times E$. Define $\N_D:\mathcal V\longrightarrow
 C^{0,\alpha}_{\rm sym}(\overline{\D_R})
 \times C^{2,\alpha}_{\rm sym}(\partial\D_R)$
by
\begin{equation*}
   \N_D(v,T,\phi)
    =\bigl(\mathcal P(v,T,\phi),\phi(R,\cdot)-c_0\bigr).
\end{equation*}
This map is smooth and satisfies $\mathcal N_D(0,T_0,U)=0$. Moreover,
\begin{equation*}
D_\phi\mathcal N_D(0,T_0,U)[\psi]
=\bigl(L_{T_0}\psi,\psi|_{\partial\mathcal D_R}\bigr)
\end{equation*}
is an isomorphism by Proposition \ref{prop:auxiliary}. The implicit function theorem therefore gives a unique solution $\phi^D_{v,T}\in E$ near $U$, depending smoothly on $(v,T)$.
Since $\min_{\overline{\D_R}}U>0$, continuity allows us to choose $\mathcal U_D$ sufficiently small that $\phi^D_{v,T}>0$ for all $(v,T)\in\mathcal U_D$. Finally, $\mathcal N_D(0,T,U)=0$ for $T$ sufficiently close to $T_0$, so local uniqueness gives $\phi^D_{0,T}=U$ whenever $(0,T)\in\mathcal U_D$.
\end{proof}

We now define the Dirichlet-to-Neumann bifurcation operator. Since $\phi^D_{v,T}(R,s)=c_0$, we have $\partial_s\phi^D_{v,T}(R,s)=0$. The Dirichlet-to-Neumann operator $G_D:\mathcal U_D\longrightarrow Y$ is given by
\begin{equation}\label{eq:boundary-map-dirichlet}
  \begin{aligned}
 G_D(v,T)(s)
 &=\bigl[\Pi\bigl(\mathcal B(v,T,\phi^D_{v,T})\bigr)\bigr](s)\\
 &=\frac{\sqrt{1+T^{-2}v'(s)^2}}{1+v(s)/R}
       \,\partial_r\phi^D_{v,T}(R,s)
 -\int_0^1
       \frac{\sqrt{1+T^{-2}v'(\sigma)^2}}{1+v(\sigma)/R}
       \,\partial_r\phi^D_{v,T}(R,\sigma)\dd\sigma.
 \end{aligned}
\end{equation}
The map is smooth, $G_D(0,T)=0$, and $G_D(v,T)=0$ precisely when the solution of \eqref{eq:dirichlet} has constant normal derivative. That constant is
\begin{equation}\label{eq:boundary-normal-constant}
 \kappa_D(v,T)
    =\int_0^1\mathcal B(v,T,\phi^D_{v,T})(s)\dd s.
\end{equation}
The function $\kappa_D$ is smooth and $\kappa_D(0,T)=\kappa=U'(R)>0$. The fixed Dirichlet value makes the tangential gradient vanish; at a zero of $G_D$, the normal flux is $g(\kappa_D(v,T))$.

\subsection{The Neumann-to-Dirichlet construction}

Fix $\kappa_0>0$ and $U=U_N(\cdot;\kappa_0)$.

\begin{proposition}[The auxiliary Neumann problem]\label{prop:neumann}
For every $T_0>0$, there is a neighborhood $\mathcal U_N$ of $(0,T_0)$ in $X\times(0,\infty)$ such that, for $(v,T)\in\mathcal U_N$, the problem
\begin{equation}\label{eq:neumann}
 \begin{cases}
 \Div\A(\nabla u^N_{v,T})=F(u^N_{v,T})
        &\text{in }\Omega_{v,T},\\
 \partial_\nu u^N_{v,T}=\kappa_0
        &\text{on }\partial\Omega_{v,T}.
 \end{cases}
\end{equation}
has a unique solution $u^N_{v,T}$ whose pullback
\begin{equation*}
  \phi^N_{v,T}=u^N_{v,T}\circ\Theta_{v,T}
\end{equation*}
belongs to $E$ and is sufficiently close to $U$ in the $C^{2,\alpha}$ norm. Moreover,
$\phi^N_{v,T}$ is positive, the map
\begin{equation*}
  \mathcal U_N\ni(v,T)\longmapsto\phi^N_{v,T}\in E
\end{equation*}
is smooth, and $\phi^N_{0,T}=U$.
\end{proposition}

\begin{proof}
Let $\mathcal V$ be a sufficiently small neighborhood of $(0,T_0,U)$ in $X\times(0,\infty)\times E$. Define $\N_N:\mathcal V\longrightarrow  C^{0,\alpha}_{\rm sym}(\overline{\D_R})
 \times C^{1,\alpha}_{\rm sym}(\partial\D_R)$
by
\begin{equation*}
  \mathcal N_N(v,T,\phi)
=\bigl(\mathcal P(v,T,\phi),\mathcal B(v,T,\phi)-\kappa_0\bigr).
\end{equation*}
This map is smooth by \eqref{eq:transformed-interior} and \eqref{eq:transformed-normal}, and satisfies $\N_N(0,T_0,U)=0$. Moreover,
\begin{equation*}
   D_\phi\N_N(0,T_0,U)[\psi]
   =\bigl(L_{T_0}\psi,\partial_{\nu_y}\psi\bigr)
\end{equation*}
is an isomorphism by Proposition \ref{prop:auxiliary}. The implicit function theorem therefore gives a unique solution $\phi^N_{v,T}\in E$ near $U$, depending smoothly on $(v,T)$. Since $\min_{\overline{\D_R}}U>0$, continuity allows us to choose $\mathcal U_N$ sufficiently small that $\phi^N_{v,T}>0$ for all $(v,T)\in\mathcal U_N$. Finally, $\N_N(0,T,U)=0$ for $T$ sufficiently close to $T_0$, so local uniqueness gives $\phi^N_{0,T}=U$ whenever $(0,T)\in\mathcal U_N$.
\end{proof}

The Neumann-to-Dirichlet bifurcation operator $G_N:\mathcal U_N\longrightarrow X$ is given by
\begin{equation}\label{eq:boundary-map}
 \begin{aligned}
 G_N(v,T)(s)
 &=\bigl[\Pi\bigl(\phi^N_{v,T}(R,\cdot)\bigr)\bigr](s)\\
 &=\phi^N_{v,T}(R,s)
   -\int_0^1\phi^N_{v,T}(R,\sigma)\dd\sigma.
 \end{aligned}
\end{equation}
The map is smooth, $G_N(0,T)=0$, and $G_N(v,T)=0$ precisely when the solution of \eqref{eq:neumann} has constant boundary value. That value is
\begin{equation}\label{eq:boundary-height}
 c_N(v,T)=\int_0^1\phi^N_{v,T}(R,s)\dd s,
\end{equation}
where $c_N$ is smooth on $\mathcal U_N$ and $c_N(0,T)=U(R)$.

\begin{remark}\label{rem:ordinary}
The auxiliary problem \eqref{eq:neumann} prescribes the ordinary normal derivative. For a general perturbation, the auxiliary solution may have a nonzero
tangential gradient on the boundary. Thus prescribing
$\partial_\nu u=\kappa_0$ is generally different from prescribing
the normal flux $\A(\nabla u)\cdot\nu=g(\kappa_0)$. At a zero of $G_N$, however, $\nabla u=\kappa_0\nu$ on the boundary, and these conditions agree. For the mean curvature flux this is the fixed contact-angle condition in Corollary \ref{cor:capillary}.
\end{remark}

\section{Linearization of the boundary operators}\label{sec:shape}

In this section, we compute the shape derivatives of both boundary operators and identify their distinct linearized boundary conditions. When both constructions are based on the same radial solution $U$, we express their linearizations using the linear Dirichlet-to-Neumann map. We then prove that both linearized operators are Fredholm of index zero and have the same kernel.

Fix $R,T>0$, let $\T=\mathbb R/\mathbb Z$, and take $w\in C^{2,\alpha}(\T)$ even with zero mean. For small $\eps$, set
\begin{equation*}
   \Theta_\eps(y,s)=\bigl((1+\eps w(s)/R)y,Ts\bigr),
 \qquad \D_R=B_R^m\times\T.
\end{equation*}
Then the physical domain is
\begin{equation*}
  \Omega_{\eps w,T}
 =\{(x,z)\in\mathbb R^m\times\mathbb R:
                  |x|<R+\eps w(z/T)\},
\end{equation*}
with period $T$ in $z$. For either auxiliary problem, write
$\phi_\eps=u_\eps\circ\Theta_\eps$.
The solution satisfies
\begin{equation*}
   \Div\A(\nabla u_\eps)=F(u_\eps),
\end{equation*}
where $\A(\xi)=\rho(|\xi|^2)\xi$, with fixed boundary value $u_\eps=c_0$ in the Dirichlet case, or fixed normal derivative $\partial_{\nu_\eps}u_\eps=\kappa_0$ in the Neumann case. In each case, let $\phi_0=U(r)$, where $r=|y|$, and set
\begin{equation*}
   p=U',\qquad \kappa=U'(R)=p(R),\qquad B=U''(R)=p'(R).
\end{equation*}
The notation $U,p,\kappa,B$ refers to the radial profile of the chosen construction. The auxiliary solutions are radial in the transverse variables.

\medskip

At a fixed interior point, let
\begin{equation*}
  \dot u(x,z)=\left.\partial_\eps u_\eps (x,z)\right|_{\eps=0},
  \qquad \dot\phi(y,s)=\left.\partial_\eps \phi_\eps(y,s)\right|_{\eps=0},
  \qquad \psi(y,s)=\dot u(y,Ts).
\end{equation*}
Differentiating $\phi_\eps(y,s)=u_\eps((1+\eps w(s)/R)y,Ts)$ gives
\begin{equation*}
   \dot\phi(y,s)
 =\psi(y,s)+\frac{w(s)}R\,y\cdot\nabla_yU(y)
 =\psi(r,s)+\frac rR p(r)w(s).
\end{equation*}
Hence
\begin{equation}\label{eq:eulerian}
 \psi(r,s)=\dot\phi(r,s)-\frac rR p(r)w(s),
\end{equation}
which also defines $\psi$ on $r=R$. In addition,
\begin{equation*}
  \dot\phi_r(r,s)
  =\psi_r(r,s)+\frac{p(r)+rp'(r)}{R} w(s).
\end{equation*}

Differentiating the physical equation with respect to $\varepsilon$ at a fixed interior point $(x,z)$ and evaluating at $\varepsilon=0$, we obtain
\begin{equation*}
   \left.\frac{\mathrm d}{\mathrm d\varepsilon}
 \left[\Div_{x,z}\A(\nabla u_\varepsilon)
       -F(u_\varepsilon)\right]\right|_{\varepsilon=0}
 =\Div_{x,z}\bigl(D\A(\nabla U)\nabla_{x,z}\dot u\bigr)
       -F'(U)\dot u=0.
\end{equation*}
For $r=|x|>0$, write $e_r=x/r$. Recalling that $\nabla U=(pe_r,0)$ and
\begin{equation*}
  D\A(\nabla U)=
 \begin{pmatrix}
 bI_m+(a-b)e_r\otimes e_r&0\\
 0&b
 \end{pmatrix},
\end{equation*}
we obtain, by radial symmetry in $x$,
\begin{equation*}
  D\A(\nabla U)\nabla_{x,z}\dot u
 =
 \begin{pmatrix}
 a\dot u_r e_r\\
 b\dot u_z
 \end{pmatrix}.
\end{equation*}
Hence the radial divergence formula gives
\begin{equation*}
   \frac1{r^{m-1}}(r^{m-1}a\dot u_r)_r
 +b\dot u_{zz}-q\dot u=0.
\end{equation*}
Since $\psi(r,s)=\dot u(r,Ts)$, we have $\psi_{ss}(r,s)=T^2\dot u_{zz}(r,Ts)$. Consequently, the shape derivative $\psi$ satisfies
\begin{equation}\label{eq:linear}
 L_T\psi
 =\frac1{r^{m-1}}(r^{m-1}a\psi_r)_r
 +T^{-2}b\psi_{ss}-q\psi=0,
 \qquad 0<r<R,
\end{equation}
where
\begin{equation*}
 a=\rho(p^2)+2p^2\rho'(p^2),\qquad
 b=\rho(p^2),\qquad q=F'(U).
\end{equation*}
Radial regularity gives $\psi_r(0,s)=0$.
Notice that the differential operator in \eqref{eq:linear} coincides with the one obtained in \eqref{eq:comparison-linear-equation} by linearizing the pulled-back equation with respect to $\phi$ on the fixed domain.

\medskip

Evaluating \eqref{eq:eulerian} and its $r$-derivative at $r=R$ gives
\begin{equation}\label{eq:trace-radial}
 \begin{aligned}
 \dot\phi(R,s)&=\psi(R,s)+\kappa w(s),\\
 \dot\phi_r(R,s)&=\psi_r(R,s)
                   +\left(\frac{\kappa}{R}+B\right)w(s).
 \end{aligned}
\end{equation}
The pulled-back normal derivative is
\begin{equation*}
   \mathcal B(\eps w,T,\phi_\eps)
 =\frac{\sqrt{1+\eps^2T^{-2}(w')^2}}{1+\eps w/R}
       (\phi_\eps)_r
  -\frac{\eps T^{-2}w'}{\sqrt{1+\eps^2T^{-2}(w')^2}}
       (\phi_\eps)_s
 \quad\text{on }r=R.
\end{equation*}
At $\eps=0$, the square-root factor has zero derivative, while
\begin{equation*}
 \left.\partial_\eps
 \frac{\sqrt{1+\eps^2T^{-2}(w')^2}}{1+\eps w/R}
 \right|_{\eps=0}=-\frac wR.
\end{equation*}
The term containing $(\phi_\eps)_s$ has zero first variation, because its coefficient vanishes at $\eps=0$ and $U_s=0$. Using \eqref{eq:trace-radial}, we therefore obtain
\begin{equation}\label{eq:normal-variation}
 \begin{aligned}
 \left.\partial_\eps
       \mathcal B(\eps w,T,\phi_\eps)\right|_{\varepsilon=0}
 &=\dot\phi_r(R,s)-\frac{\kappa}{R}w(s)\\
 &=\psi_r(R,s)
       +\left(\frac{\kappa}{R}+B\right)w(s)
       -\frac{\kappa}{R}w(s)\\
 &=\psi_r(R,s)+Bw(s).
 \end{aligned}
\end{equation}

\medskip

For the Dirichlet construction, $\phi_\eps^D(R,s)=c_0$ implies $\dot\phi^D(R,s)=0$. Thus \eqref{eq:trace-radial} gives
\begin{equation}\label{eq:shapePDE-dirichlet}
 \begin{cases}
 L_T\psi_D=0,&0<r<R,\\
 (\psi_D)_r(0,s)=0,\qquad \psi_D(R,s)=-\kappa w(s).
 \end{cases}
\end{equation}

For the Neumann construction, $\mathcal B(\eps w,T,\phi_\eps^N)=\kappa_0$ has zero derivative in $\eps$. By \eqref{eq:normal-variation},
\begin{equation}\label{eq:shapePDE}
 \begin{cases}
 L_T\psi_N=0,&0<r<R,\\
 (\psi_N)_r(0,s)=0,\qquad (\psi_N)_r(R,s)=-Bw(s).
 \end{cases}
\end{equation}
In both problems, $\psi_i$ is even and $1$-periodic in $s$, and the coefficients of $L_T$ are evaluated at the corresponding radial profile.

\subsection{The Dirichlet-to-Neumann linearization}

For the operator \eqref{eq:boundary-map-dirichlet}, we set
\begin{equation*}
   H_D(T)=D_vG_D(0,T):X\longrightarrow Y.
\end{equation*}
\begin{proposition}[Dirichlet shape derivative]\label{prop:shape-dirichlet}
For $w\in X$, let $\psi_D$ be the regular solution of \eqref{eq:shapePDE-dirichlet}. It is even and $1$-periodic in $s$ and has zero axial mean. Moreover,
\begin{equation}\label{eq:H-dirichlet}
 H_D(T)w=Bw+(\psi_D)_r(R,\cdot).
\end{equation}
\end{proposition}

\begin{proof}
Define the axial average
\begin{equation*}
  \overline\psi_D(r)=\int_0^1\psi_D(r,s)\,ds.
\end{equation*}
Averaging \eqref{eq:shapePDE-dirichlet} in $s$, using periodicity and $\int_0^1w(s)\,ds=0$, gives
\begin{equation*}
\begin{cases}
\bigl(r^{m-1}a\,\overline\psi_D'\bigr)'
-r^{m-1}q\,\overline\psi_D=0,&0<r<R,\\
\overline\psi_D'(0)=0,\qquad \overline\psi_D(R)=0.
\end{cases}
\end{equation*}
By uniqueness for the homogeneous Dirichlet problem in Proposition \ref{prop:auxiliary}, $\overline\psi_D\equiv0$. Consequently,
\begin{equation*}
  \int_0^1\bigl((\psi_D)_r(R,s)+Bw(s)\bigr)\,ds
=\overline\psi_D'(R)+B\int_0^1w(s)\,ds=0.
\end{equation*}
Finally, the definition of $G_D$ and the boundary variation formula \eqref{eq:normal-variation} yield
\begin{equation*}
\begin{aligned}
H_D(T)w
&=\Pi\bigl((\psi_D)_r(R,\cdot)+Bw\bigr)\\
&=(\psi_D)_r(R,\cdot)+Bw,
\end{aligned}
\end{equation*}
as claimed.
\end{proof}

\subsection{The Neumann-to-Dirichlet linearization}

We differentiate the operator \eqref{eq:boundary-map} and set
\begin{equation*}
 H_N(T)=D_vG_N(0,T):X\longrightarrow X.
\end{equation*}
\begin{proposition}[Neumann shape derivative]\label{prop:shape}
For $w\in X$, let $\psi_N$ be the regular solution of \eqref{eq:shapePDE}. It is even and $1$-periodic in $s$ and has zero axial mean. Moreover,
\begin{equation}\label{eq:H}
 H_N(T)w=\kappa w+\psi_N(R,\cdot).
\end{equation}
\end{proposition}

\begin{proof}
Define the axial average
\begin{equation*}
 \overline\psi_N(r)=\int_0^1\psi_N(r,s)\dd s.
\end{equation*}
Averaging \eqref{eq:shapePDE} in $s$, using periodicity and $\int_0^1w(s)\dd s=0$, gives
\begin{equation*}
   \begin{cases}
 (r^{m-1}a\overline\psi_N')'-r^{m-1}q\overline\psi_N=0,
       &0<r<R,\\
 \overline\psi_N'(0)=0,\qquad \overline\psi_N'(R)=0.
 \end{cases}
\end{equation*}
By uniqueness for the homogeneous Neumann problem in Proposition \ref{prop:auxiliary}, $\overline\psi_N\equiv0$. Consequently,
\begin{equation*}
   \int_0^1\bigl(\psi_N(R,s)+\kappa w(s)\bigr)\dd s
 =\overline\psi_N(R)+\kappa\int_0^1w(s)\dd s=0.
\end{equation*}
Finally, differentiating \eqref{eq:boundary-map} and using the trace variation in \eqref{eq:trace-radial} yields
\begin{equation*}
 \begin{aligned}
 H_N(T)w
 &=\Pi\bigl(\dot\phi^N(R,\cdot)\bigr)\\
 &=\Pi\bigl(\psi_N(R,\cdot)+\kappa w\bigr)
   =\psi_N(R,\cdot)+\kappa w,
 \end{aligned}
\end{equation*}
which proves \eqref{eq:H}.
\end{proof}

\subsection{The linear boundary isomorphism and Fredholm properties}

We express both derivatives through the linear Dirichlet-to-Neumann map at a fixed radial state.

\begin{lemma}[The linear Dirichlet-to-Neumann map]\label{lem:DN}
For $w\in X$, let $\psi_w$ solve $L_T\psi_w=0$ with $\psi_w(R,s)=w(s)$, and set
\begin{equation*}
   \mathcal D_Tw=(\psi_w)_r(R,\cdot).
\end{equation*}
Then $\mathcal D_T:X\to Y$ is a bounded isomorphism and satisfies
\begin{equation*}
   \int_0^1(\mathcal D_Tw)z\dd s
   =\int_0^1w(\mathcal D_Tz)\dd s
       \qquad(w,z\in X).
\end{equation*}
\end{lemma}

\begin{proof}
For $w\in X$, Proposition~\ref{prop:auxiliary} gives a unique solution $\psi_w\in E$ of
\begin{equation*}
 \begin{cases}
 L_T\psi_w=0 &\text{in }\D_R,\\
 \psi_w=w &\text{on }\partial\D_R,
 \end{cases}
\end{equation*}
satisfying the estimate
\begin{equation*}
 \norm{\psi_w}_{C^{2,\alpha}(\overline{\D_R})}
 \leq C\norm{w}_{C^{2,\alpha}(\T)}.
\end{equation*}
We first show that $\mathcal D_Tw$ has zero mean. Define
\begin{equation*}
 \overline{\psi}_w(r):=\int_0^1\psi_w(r,s)\dd s.
\end{equation*}
Since $a,b,q$ depend only on $r$ and periodicity gives
\begin{equation*}
 \int_0^1(\psi_w)_{ss}(r,s)\dd s
 =(\psi_w)_s(r,1)-(\psi_w)_s(r,0)=0,
\end{equation*}
integrating \eqref{eq:linear} with respect to $s$ yields
\begin{equation}\label{eq:psi_ave}
 \begin{cases}
 (r^{m-1}a\overline{\psi}_w')'
 -r^{m-1}q\overline{\psi}_w=0,
 &0<r<R,\\
 \overline{\psi}_w'(0)=0,\qquad
 \displaystyle\overline{\psi}_w(R)
 =\int_0^1w(s)\dd s=0.
 \end{cases}
\end{equation}
By uniqueness of the homogeneous Dirichlet problem, $\overline{\psi}_w\equiv0$. In particular,
\begin{equation*}
 \int_0^1\mathcal D_Tw\dd s
 =\int_0^1(\psi_w)_r(R,s)\dd s
 =\overline{\psi}_w'(R)=0.
\end{equation*}
Since $\psi_w$ is even in $s$, so is $\mathcal D_Tw$. Thus $\mathcal D_Tw\in Y$, and the trace estimate gives
\begin{equation*}
 \norm{\mathcal D_Tw}_Y
 \leq C\norm{\psi_w}_{C^{2,\alpha}(\overline{\D_R})}
 \leq C\norm{w}_X.
\end{equation*}

To construct the inverse, take $h\in Y$ and let $\eta_h\in E$ be the unique solution of
\begin{equation*}
 \begin{cases}
 L_T\eta_h=0 &\text{in }\D_R,\\
 \partial_{\nu_y}\eta_h=h &\text{on }\partial\D_R.
 \end{cases}
\end{equation*}
The same averaging argument shows that $\overline{\eta}_h$ satisfies the homogeneous radial equation in \eqref{eq:psi_ave}, now with
\begin{equation*}
 \overline{\eta}_h'(0)=0,\qquad
 \overline{\eta}_h'(R)=\int_0^1h(s)\dd s=0.
\end{equation*}
By uniqueness of the homogeneous Neumann problem, $\overline{\eta}_h\equiv0$. Consequently,
\begin{equation*}
 K_Th:=\eta_h(R,\cdot)\in X,\qquad
 \norm{K_Th}_X\leq C\norm{h}_Y.
\end{equation*}
By uniqueness of the Dirichlet and Neumann problems, respectively, we have
\begin{equation*}
 \psi_{K_Th}=\eta_h,\qquad
 \eta_{\mathcal D_Tw}=\psi_w.
\end{equation*}
Taking the corresponding boundary traces gives
\begin{equation*}
 \mathcal D_TK_Th=(\eta_h)_r(R,\cdot)=h,\qquad
 K_T\mathcal D_Tw=\psi_w(R,\cdot)=w.
\end{equation*}
Hence $\mathcal D_T:X\to Y$ is a bounded isomorphism with inverse $K_T$.

Finally, let $w,z\in X$. Since $L_T\psi_w=0$ and $M_T\nu_y=a(R)\nu_y$ on $\partial\D_R$, integration by parts gives
\begin{equation*}
 \begin{aligned}
 \mathcal E_T(\psi_w,\psi_z)
 &=\int_{\D_R}
 \bigl(M_T\nabla\psi_w\cdot\nabla\psi_z
       +q\psi_w\psi_z\bigr)\dd y\dd s\\
 &=\int_{\partial\D_R}
   (M_T\nabla\psi_w\cdot\nu_y)\psi_z\dd S\\
 &=a(R)\int_{\partial\D_R}(\psi_w)_r\psi_z\dd S\\
 &=a(R)|\partial B_R^m|
   \int_0^1(\mathcal D_Tw)z\dd s.
 \end{aligned}
\end{equation*}
Interchanging $w$ and $z$ and using the symmetry of $\mathcal E_T$, we obtain
\begin{equation*}
 \int_0^1(\mathcal D_Tw)z\dd s
 =\int_0^1w(\mathcal D_Tz)\dd s,
\end{equation*}
since $a(R)|\partial B_R^m|>0$. For $m=1$, the boundary measure $|\partial B_R^1|$ equals $2$.
\end{proof}

\begin{remark}\label{N-t0D}
Since $K_T=\mathcal D_T^{-1}$ by Lemma~\ref{lem:DN}, the
factorizations and the Fredholm argument in
Proposition~\ref{prop:fredholm} can equivalently be expressed
in terms of the Neumann-to-Dirichlet map $K_T:Y\to X$.
\end{remark}

\begin{proposition}\label{prop:fredholm}
Suppose that the Dirichlet-to-Neumann and Neumann-to-Dirichlet constructions use the same radial state $U$, with $c_0=U(R)$ and $\kappa_0=U'(R)$. For every $T>0$, both $H_D(T):X\to Y$ and $H_N(T):X\to X$ are Fredholm of index zero and symmetric in the $L^2(\T)$ pairing on $X\times X$. Let $J:X\hookrightarrow Y$ denote the natural inclusion, defined by $Jw=w$. Then
\begin{equation}\label{eq:comparison-operator-factorization}
 \begin{aligned}
 H_D(T)&=BJ-\kappa\mathcal D_T
       =-\mathcal D_T H_N(T),\\
 H_N(T)&=\kappa I_X-B\mathcal D_T^{-1}J
       =-\mathcal D_T^{-1}H_D(T).
 \end{aligned}
\end{equation}
In particular, $\Ker H_D(T)=\Ker H_N(T)$.
\end{proposition}

\begin{proof}
The Dirichlet shape derivative in \eqref{eq:shapePDE-dirichlet} has boundary value $-\kappa w$, so the definition of $\mathcal D_T$ gives
\begin{equation*}
 (\psi_D)_r(R,\cdot)=-\kappa\mathcal D_Tw.
\end{equation*}
Similarly, the Neumann shape derivative in \eqref{eq:shapePDE} has normal derivative $-Bw$. By Lemma \ref{lem:DN}, its boundary trace is
\begin{equation*}
 \psi_N(R,\cdot)=-B\mathcal D_T^{-1}Jw.
\end{equation*}
Substituting these identities into \eqref{eq:H-dirichlet} and
\eqref{eq:H} yields
\begin{equation*}
 H_D(T)=BJ-\kappa\mathcal D_T,
 \qquad H_N(T)=\kappa I_X-B\mathcal D_T^{-1}J.
\end{equation*}
Consequently,
\begin{equation*}
 -\mathcal D_TH_N(T)=-\kappa\mathcal D_T+BJ=H_D(T).
\end{equation*}
Since $\mathcal D_T$ is an isomorphism, this also gives $H_N(T)=-\mathcal D_T^{-1}H_D(T)$ and $\Ker H_D(T)=\Ker H_N(T)$.

The compact embedding of $C^{2,\alpha}(\T)$ into $C^{1,\alpha}(\T)$ implies that $J:X\to Y$ is compact. Hence both $BJ$ and $\mathcal D_T^{-1}J$ are compact. Since $\kappa>0$, $H_D(T)$ and $H_N(T)$ are compact perturbations of the isomorphisms $-\kappa\mathcal D_T$ and $\kappa I_X$, respectively. Both are therefore Fredholm of index zero.

The symmetry of $H_D(T)$ follows from Lemma \ref{lem:DN} and the fact that $J$ does not change functions. For $H_N(T)$, take $w,z\in X$ and set $f=\mathcal D_T^{-1}Jw$ and $h=\mathcal D_T^{-1}Jz$. The same lemma gives
\begin{equation*}
   \int_0^1fz\dd s
 =\int_0^1f\mathcal D_Th\dd s
 =\int_0^1(\mathcal D_Tf)h\dd s
 =\int_0^1wh\dd s.
\end{equation*}
Thus $\mathcal D_T^{-1}J$ is symmetric in the $L^2(\T)$ pairing, and so is $H_N(T)$.
\end{proof}

\section{The radial spectral function}\label{sec:spectrum}

In this section, we determine when the linearized Dirichlet-to-Neumann operator $H_D(T):X\to Y$ and Neumann-to-Dirichlet operator $H_N(T):X\to X$ have a nontrivial kernel, and how their Fourier multipliers cross zero.

We use a Fourier-mode reduction as in \cite[Proposition 3.1]{FMW} and \cite[Section 3]{SS} to express the multipliers through boundary derivatives of radial solutions. Monotonicity and endpoint estimates then determine their zeros.

Fix a radial solution $U$ from Proposition \ref{prop:radial-dirichlet} or \ref{prop:radial-profile}. We consider the Dirichlet-to-Neumann and Neumann-to-Dirichlet linearizations at this same state, with boundary data $c_0=U(R)$ and $\kappa_0=U'(R)$, respectively.

Note that even, $1$-periodic boundary data with zero mean have a cosine expansion in the modes $\cos(2\pi ks)$, $k\geq1$. To determine the action of $\mathcal D_T$ on each Fourier mode, we consider the Dirichlet problem in Lemma \ref{lem:DN} with boundary data $e_k(s)=\cos(2\pi ks)$, namely,
\begin{equation*}
 \begin{cases}
 L_T\psi=0 &\text{in }\D_R,\\
 \psi=\cos(2\pi ks) &\text{on }\partial\D_R.
 \end{cases}
\end{equation*}
As shown in the proof of Lemma~\ref{lem:DN}, $\psi$ has zero mean in $s$ for each $r$. For $j\geq1$, set
\begin{equation*}
 \psi_j(r)=2\int_0^1\psi(r,s)\cos(2\pi js)\dd s,
 \qquad \lambda_j=\left(\frac{2\pi j}{T}\right)^2.
\end{equation*}
We take the $j$th cosine coefficient in \eqref{eq:linear} and integrate twice by parts in $s$. Since $a,b,q$ depend only on $r$, we obtain
\begin{equation*}
 (r^{m-1}a\psi_j')'-r^{m-1}(q+\lambda_j b)\psi_j=0,
 \qquad 0<r<R.
\end{equation*}
Here $\lambda_j$ is the eigenvalue of $-T^{-2}\partial_{ss}$ corresponding to $e_j$. Radial regularity and the prescribed boundary value give $\psi_j'(0)=0$ and $\psi_j(R)=\delta_{jk}$. For $j\ne k$, the function $\psi_j e_j$ solves the homogeneous Dirichlet problem for $L_T$, so $\psi_j\equiv0$ by uniqueness. The remaining coefficient $\psi_k$ solves \eqref{eq:h} with $\lambda=\lambda_k$. Since $\psi$ is even in $s$, we conclude that
\begin{equation*}
 \psi(r,s)=h_{\lambda_k}(r)e_k(s).
\end{equation*}

We now consider \eqref{eq:h} for all $\lambda\geq0$. The Fourier multipliers of the two linearizations are then expressed in terms of
\begin{equation*}
  d(\lambda)=h_\lambda'(R).
\end{equation*}
The monotonicity and endpoint behavior of $d$ then determine where these multipliers vanish and show that their derivatives with respect to $\lambda$ are nonzero at the zeros.
We have $a,b,q>0$ on $[0,R]$ and $B>0$. We set
\begin{equation}\label{eq:P}
  P(r)=r^{m-1}a(r).
\end{equation}
\begin{remark}\label{rem:mode-DT}
The choice of $d$ is motivated by the operator identities \eqref{eq:comparison-operator-factorization}:
\begin{equation*}
  H_D(T)=BJ-\kappa\mathcal D_T,
 \qquad H_N(T)=-\mathcal D_T^{-1}H_D(T).
\end{equation*}
For the boundary value $e_k$, the solution computed above is
$h_{\lambda_k}(r)e_k(s)$. Taking its normal derivative as in
Lemma~\ref{lem:DN} gives
\begin{equation*}
 (\mathcal D_Te_k)(s)
 =\left.\partial_r\bigl(h_{\lambda_k}(r)e_k(s)\bigr)\right|_{r=R}
 =h_{\lambda_k}'(R)e_k(s)
 =d(\lambda_k)(Je_k)(s).
\end{equation*}
Here $J:X\hookrightarrow Y$ is the inclusion. We henceforth write $e_k$ for $Je_k$ in $Y$. Thus the same mode $e_k$ corresponds to the axial eigenvalue $\lambda_k$ and to the Dirichlet-to-Neumann eigenvalue $d(\lambda_k)$. Studying $d$ determines when the multipliers of $H_D(T)$ and $H_N(T)$ vanish, and hence when their kernels are nontrivial.
\end{remark}

\begin{lemma}\label{lem:d}
Problem \eqref{eq:h} has a unique regular solution $h_\lambda$, depending smoothly on $\lambda\geq0$ in $C^k([0,R])$ for every finite $k$. It satisfies $h_\lambda>0$ on $[0,R]$ and $h_\lambda'>0$ on $(0,R]$, and its boundary derivative satisfies
\begin{equation}\label{eq:dprime}
 d'(\lambda)=
 \frac{\displaystyle\int_0^R b(r)h_\lambda(r)^2r^{m-1}\dd r}
      {R^{m-1}a(R)}>0.
\end{equation}
Moreover, $d(\lambda)\to\infty$ as $\lambda\to\infty$.
\end{lemma}

\begin{proof}
Let $M_y$ be the $m\times m$ coefficient matrix
\begin{equation*}
  M_y(y)=b(r)I_m+(a(r)-b(r))\frac{y\otimes y}{r^2},
 \qquad r=|y|>0,
\end{equation*}
with its smooth extension $M_y(0)=\rho(0)I_m$ at the origin. It is the matrix acting on the $y$-variables in \eqref{eq:MT} and is uniformly elliptic on $\overline{B_R^m}$. For $\lambda\geq0$, consider the Dirichlet problem
\begin{equation*}
   \begin{cases}
 \Div_y(M_y\nabla_y H_\lambda)-(q+\lambda b)H_\lambda=0
       &\text{in }B_R^m,\\
 H_\lambda=1&\text{on }\partial B_R^m.
 \end{cases}
\end{equation*}
Since $q+\lambda b\geq\mu>0$, the coercive energy argument used in Proposition \ref{prop:auxiliary}, followed by elliptic regularity, gives a unique solution smooth up to the boundary. The Dirichlet operator depends smoothly on $\lambda$ and is invertible for every $\lambda\geq0$; its inverse therefore depends smoothly on $\lambda$ as well. Elliptic regularity gives this smooth dependence in every finite $C^k$ norm.

The problem is invariant under rotations and reflections in $y$. Uniqueness therefore implies that $H_\lambda(y)=h_\lambda(|y|)$; for $m=1$, this means that $H_\lambda$ is even. Smoothness at the origin gives $h_\lambda'(0)=0$, so $h_\lambda$ is the unique regular solution of \eqref{eq:h}. The maximum principle gives $0<H_\lambda\leq1$ on $\overline{B_R^m}$. Integrating the radial equation from $0$ to $r$, and using $P(r)h_\lambda'(r)\to0$ as $r\to0$, yields
\begin{equation*}
 P(r)h_\lambda'(r)
 =\int_0^r (q(t)+\lambda b(t))h_\lambda(t)t^{m-1}\dd t>0
 \qquad (0<r\leq R).
\end{equation*}
Thus $h_\lambda'>0$ on $(0,R]$ and $d(\lambda)>0$. For $\dot h=\partial_\lambda h_\lambda$, differentiating \eqref{eq:h} gives
\begin{equation}\label{eq:dot-h}
   (P\dot h')'-r^{m-1}(q+\lambda b)\dot h
   =r^{m-1}b h_\lambda,
 \qquad \dot h'(0)=0,\quad \dot h(R)=0.
\end{equation}
Multiplying \eqref{eq:dot-h} by $h_\lambda$ and subtracting
\eqref{eq:h} multiplied by $\dot h$ gives
\begin{equation*}
   \big[P(h_\lambda\dot h'-\dot h h_\lambda')\big]'
       =r^{m-1}b h_\lambda^2.
\end{equation*}
The center term vanishes by regularity, including for $m=1$ since $h_\lambda'(0)=\dot h'(0)=0$. At $R$, the term is $P(R)\dot h'(R)$ because $h_\lambda(R)=1$ and $\dot h(R)=0$. Integration therefore gives
\begin{equation*}
   P(R)d'(\lambda)=\int_0^R r^{m-1}b h_\lambda^2\dd r,
\end{equation*}
and proves \eqref{eq:dprime}.

Multiplying \eqref{eq:h} by $h_\lambda$ and integrating by parts also gives
\begin{equation}\label{eq:denergy}
 P(R)d(\lambda)=
 \int_0^R\big(a(h_\lambda')^2+
                    (q+\lambda b)h_\lambda^2\big)r^{m-1}\dd r.
\end{equation}
The positive lower bounds for $a$ and $b$ on $[R/2,R]$ give, with $C_0>0$ independent of $\lambda$,
\begin{equation*}
 P(R)d(\lambda)\geq
 C_0\int_{R/2}^R\big((h_\lambda')^2+\lambda h_\lambda^2\big)\dd r.
\end{equation*}
For $\lambda>0$, set $\ell=R/2$ and define
\begin{equation*}
 E_\lambda[z]=\int_\ell^R\big((z')^2+\lambda z^2\big)\dd r,
 \qquad z\in H^1(\ell,R).
\end{equation*}
We minimize $E_\lambda$ subject to $z(R)=1$, leaving $z(\ell)$ free.
At a critical point $z$, the first variation gives
\begin{equation*}
 \int_\ell^R(z'\zeta'+\lambda z\zeta)\dd r=0
 \qquad\text{for all }\zeta\in H^1(\ell,R)
 \text{ with }\zeta(R)=0.
\end{equation*}
Taking $\zeta\in C_c^\infty(\ell,R)$ first yields $z''=\lambda z$ in the weak sense. Since $\lambda z\in L^2(\ell,R)$, we have $z\in H^2(\ell,R)$. Integrating by parts for general admissible variations now gives $z'(\ell)\zeta(\ell)=0$. As $\zeta(\ell)$ is arbitrary, we obtain
\begin{equation}\label{eq:z}
 \begin{cases}
   z''=\lambda z,&\\
   z'(\ell)=0,\qquad z(R)=1.&
 \end{cases}
\end{equation}
Solving this problem gives
\begin{equation*}
 z_\lambda(r)=
 \frac{\cosh(\sqrt\lambda(r-\ell))}
      {\cosh(\sqrt\lambda(R-\ell))}.
\end{equation*}
For any admissible $z$, write $z=z_\lambda+\zeta$, so that $\zeta(R)=0$. The first-variation identity gives
\begin{equation*}
 \begin{aligned}
 E_\lambda[z]
 &=E_\lambda[z_\lambda]+2\int_\ell^R
   (z_\lambda'\zeta'+\lambda z_\lambda\zeta)\dd r+E_\lambda[\zeta]\\
 &=E_\lambda[z_\lambda]+E_\lambda[\zeta]\\
 &\geq E_\lambda[z_\lambda],
 \end{aligned}
\end{equation*}
with equality if and only if $\zeta\equiv0$. Hence $z_\lambda$ is the unique minimizer. By \eqref{eq:z}, we obtain
\begin{equation*}
  \begin{aligned}
 E_\lambda[z_\lambda]
 &=\big[z_\lambda z_\lambda'\big]_\ell^R
   =z_\lambda'(R)\\
 &=\sqrt\lambda\tanh\big(\sqrt\lambda(R-\ell)\big)
   =\sqrt\lambda\tanh(\sqrt\lambda R/2).
 \end{aligned}
\end{equation*}
Since $h_\lambda\in H^1(\ell,R)$ and $h_\lambda(R)=1$, the minimizing property of $z_\lambda$ gives
\begin{equation*}
  E_\lambda[h_\lambda]\geq E_\lambda[z_\lambda].
\end{equation*}
Combining this inequality with the preceding energy estimate yields
\begin{equation*}
  d(\lambda)\geq\frac{C_0}{P(R)}E_\lambda[h_\lambda]
 \geq\frac{C_0}{P(R)}\sqrt\lambda\tanh(\sqrt\lambda R/2)
 \longrightarrow\infty.
\end{equation*}
\end{proof}

\begin{lemma}\label{lem:zero}
The zero-frequency boundary derivative satisfies
\begin{equation*}
 0<d(0)<\frac B\kappa.
\end{equation*}
\end{lemma}

\begin{proof}
Lemma \ref{lem:d} gives $d(0)>0$. To prove the upper bound, we compare $h_0$ with $p=U'$. Differentiating the radial equation \eqref{eq:radial-equation} for $U$ gives, for $r>0$,
\begin{equation*}
  (Pp')'+\frac{m-1}{r}\left(r^{m-1}g(p)\right)'
  -(m-1)r^{m-3}g(p)=r^{m-1}q p+\frac{m-1}{r}r^{m-1}F(U),
\end{equation*}
where $q=F'(U)$ and $P=r^{m-1}g'(p)$.
Using \eqref{eq:radial-equation} to cancel the terms containing
$F(U)$, we obtain
\begin{equation}\label{eq:p-equation}
 (Pp')'=r^{m-1}q p+(m-1)r^{m-3}b p,
\end{equation}
where $b=g(p)/p$ as in \eqref{eq:coefficients}. The last term is absent when $m=1$. For $m\geq2$, its coefficient $m-1$ is the first nonzero eigenvalue of $-\Delta_{\mathbb S^{m-1}}$; it arises from the angular part of the full linearized operator when comparing with $U'$. On the other hand, \eqref{eq:h} at $\lambda=0$ gives
\begin{equation}\label{eq:h_0}
 (Ph_0')'=r^{m-1}qh_0.
\end{equation}
Define the comparison quantity
\begin{equation*}
  W(r)=P(r)\big(p(r)h_0'(r)-h_0(r)p'(r)\big).
\end{equation*}
Differentiating $W$ and using \eqref{eq:p-equation} and \eqref{eq:h_0}, we have
\begin{equation}\label{eq:W}
 W'=p(Ph_0')'-h_0(Pp')'=-(m-1)r^{m-3}b p h_0.
\end{equation}
Since $p(R)=\kappa$, $p'(R)=B$, $h_0(R)=1$ and
$h_0'(R)=d(0)$, we have
\begin{equation*}
  W(R)=P(R)\big(\kappa d(0)-B\big).
\end{equation*}
It therefore suffices to show that $W(R)<0$.

If $m\geq2$, then $P(r)=r^{m-1}a(r)\to0$ as $r\to0$. The regularity of $p$ and $h_0$ implies that $ph_0'-h_0p'$ remains bounded near $r=0$. Thus $W(0):=\lim_{r\to0}W(r)=0$. Since $p(0)=0$ and $p$ is smooth, $p(r)=O(r)$ as $r\to0$. The functions $b$ and $h_0$ are bounded near $r=0$, so
$r^{m-3}b(r)p(r)h_0(r)=O(r^{m-2})$. Then the right-hand side of \eqref{eq:W} is integrable near $r=0$. Integrating \eqref{eq:W} gives
\begin{equation}\label{eq:W-high}
 P(R)\big(\kappa d(0)-B\big)
% =P(R)\big(p(R) h_0'(R)-h_0(R)p'(R)\big)
 =W(R)
 =-(m-1)\int_0^Rr^{m-3}b p h_0\dd r<0.
\end{equation}
The strict inequality follows from $b,p,h_0>0$ on $(0,R]$.

If $m=1$, then $P=a$ and $W'=0$. The radial equation \eqref{eq:radial-equation} at the center gives $a(0)p'(0)=F(U(0))$. Since $p(0)=0$, we obtain
\begin{equation}\label{eq:W-strip}
 \begin{aligned}
 a(R)\big(\kappa d(0)-B\big)
 &=W(R)=W(0)\\
 &=-a(0)p'(0)h_0(0)=-F(U(0))h_0(0)<0.
 \end{aligned}
\end{equation}
Here $F(U(0))>0$ follows from $U(0)>0$, $F(0)=0$ and $F'>0$. In either case, dividing by $P(R)\kappa>0$ yields $d(0)<B/\kappa$, completing the proof.
\end{proof}

\begin{proposition}\label{prop:multipliers}
For $e_k(s)=\cos(2\pi ks)$, $k\geq1$, we have
\begin{equation}\label{eq:multiplier}
 \begin{gathered}
 \lambda_k=\frac{4\pi^2k^2}{T^2},\qquad
 \mathcal D_Te_k=d(\lambda_k)e_k,\\
 H_D(T)e_k=\sigma(\lambda_k)e_k,\qquad
 H_N(T)e_k=\eta(\lambda_k)e_k,
 \end{gathered}
\end{equation}
where the Dirichlet and Neumann multipliers are, respectively,
\begin{equation}\label{eq:comparison-multiplier-factorization}
 \begin{aligned}
 \sigma(\lambda)&=B-\kappa d(\lambda)
               =-d(\lambda)\eta(\lambda),\\
 \eta(\lambda)&=\kappa-\frac{B}{d(\lambda)}.
 \end{aligned}
\end{equation}
The functions $\sigma$ and $\eta$ are strictly decreasing and strictly increasing, respectively, with a unique common zero $\lambda_*>0$ satisfying $d(\lambda_*)=B/\kappa$. Below this zero, $\sigma>0>\eta$; above it, $\sigma<0<\eta$.
\end{proposition}

\begin{proof}
Fix $k\geq1$ and set $\lambda_k=(2\pi k/T)^2$. By Remark \ref{rem:mode-DT}, the Dirichlet solution with boundary value $e_k$ is $h_{\lambda_k}e_k$, and $\mathcal D_Te_k=d(\lambda_k)e_k$.

For the Dirichlet shape derivative with $w=e_k$, \eqref{eq:shapePDE-dirichlet} prescribes $\psi_{D,k}(R,s)=-\kappa e_k(s)$. Since $h_{\lambda_k}(R)=1$, linearity and uniqueness give
\begin{equation*}
   \psi_{D,k}(r,s)=-\kappa h_{\lambda_k}(r)e_k(s),
 \qquad
 (\psi_{D,k})_r(R,s)=-\kappa d(\lambda_k)e_k(s).
\end{equation*}
Substituting into \eqref{eq:H-dirichlet}, we obtain
\begin{equation*}
  \begin{aligned}
 H_D(T)e_k
 &=Be_k+(\psi_{D,k})_r(R,\cdot)\\
 &=\bigl(B-\kappa d(\lambda_k)\bigr)e_k
 =\sigma(\lambda_k)e_k.
 \end{aligned}
\end{equation*}

For the Neumann shape derivative, \eqref{eq:shapePDE} prescribes $(\psi_{N,k})_r(R,s)=-Be_k(s)$. A solution of the form $\psi_{N,k}=C h_{\lambda_k}e_k$ satisfies this condition precisely when
\begin{equation*}
   C h_{\lambda_k}'(R)=C d(\lambda_k)=-B.
\end{equation*}
Since $d(\lambda_k)>0$ by Lemma \ref{lem:d}, the unique Neumann solution and its boundary value are
\begin{equation*}
  \psi_{N,k}(r,s)
 =-\frac{B}{d(\lambda_k)}h_{\lambda_k}(r)e_k(s),
 \qquad
 \psi_{N,k}(R,s)=-\frac{B}{d(\lambda_k)}e_k(s).
\end{equation*}
Formula \eqref{eq:H} therefore gives
\begin{equation*}
  \begin{aligned}
 H_N(T)e_k
 &=\kappa e_k+\psi_{N,k}(R,\cdot)\\
 &=\left(\kappa-\frac{B}{d(\lambda_k)}\right)e_k
 =\eta(\lambda_k)e_k.
 \end{aligned}
\end{equation*}
This proves \eqref{eq:multiplier}. The expressions for the multipliers also give
\begin{equation*}
   -d(\lambda)\eta(\lambda)
 =-d(\lambda)\left(\kappa-\frac{B}{d(\lambda)}\right)
 =B-\kappa d(\lambda)=\sigma(\lambda).
\end{equation*}

Finally, Lemmas \ref{lem:d} and \ref{lem:zero} give
\begin{equation*}
  0<d(0)<\frac B\kappa,\qquad
 d'(\lambda)>0,\qquad
 \lim_{\lambda\to\infty}d(\lambda)=\infty.
\end{equation*}
By continuity and strict monotonicity, there is a unique $\lambda_*>0$ such that $d(\lambda_*)=B/\kappa$. The formulas for $\sigma$ and $\eta$ show that each vanishes exactly when $d(\lambda)=B/\kappa$, so $\lambda_*$ is their unique common zero. Moreover,
\begin{equation*}
  \sigma'(\lambda)=-\kappa d'(\lambda)<0,
 \qquad
 \eta'(\lambda)=\frac{B d'(\lambda)}{d(\lambda)^2}>0.
\end{equation*}
Thus $\sigma$ is strictly decreasing and $\eta$ is strictly increasing. Since both vanish at $\lambda_*$, we have $\sigma>0>\eta$ for $0\leq\lambda<\lambda_*$ and $\sigma<0<\eta$ for $\lambda>\lambda_*$.
\end{proof}

\begin{remark}[Relation with quadratic forms]
\label{rem:spectral-quadratic-form}
The scalar reduction used here has a variational interpretation, related to the quadratic-form approaches of \cite[Section 6, Lemmas 6.1-6.2]{RSW} and \cite[equations (5.4)-(5.7)]{LS}. For $\lambda\geq0$ and $v\in H^1_{\mathrm{rad}}(B_R^m)$, write $v(r)$ for its radial profile and define
\begin{equation*}
  \begin{aligned}
 \mathcal E_\lambda[v]
 &=\int_0^R\bigl(a(v')^2+(q+\lambda b)v^2\bigr)r^{m-1}\dd r,\\
 \mathcal Q_\lambda[v]
 &=\mathcal E_\lambda[v]-P(R)\frac B\kappa\,v(R)^2.
 \end{aligned}
\end{equation*}
Integration by parts in the equation for $h_\lambda$ gives $\mathcal E_\lambda[h_\lambda]=P(R)d(\lambda)$. For any $v$, write $v=c h_\lambda+\zeta$, where $c=v(R)$ and $\zeta(R)=0$. The weak equation for $h_\lambda$ makes the cross term vanish, yielding
\begin{equation*}
   \mathcal Q_\lambda[v]
 =\mathcal E_\lambda[\zeta]
  +P(R)\left(d(\lambda)-\frac B\kappa\right)c^2.
\end{equation*}
In particular, $P(R)d(\lambda)$ is the minimum of $\mathcal E_\lambda[v]$ over radial functions with $v(R)=1$. Since $\mathcal E_\lambda[\zeta]>0$ for $\zeta\ne0$, Proposition \ref{prop:multipliers} shows that $\mathcal Q_\lambda$ has a negative direction for $0\leq\lambda<\lambda_*$ and is positive definite for $\lambda>\lambda_*$. At $\lambda=\lambda_*$, it is nonnegative and vanishes precisely on $\spanop\{h_{\lambda_*}\}$. Thus $d(\lambda_*)=B/\kappa$ identifies the unique parameter at which the associated radial Robin problem, with boundary condition $v'(R)=(B/\kappa)v(R)$, has a nontrivial kernel.
\end{remark}

\section{Local bifurcation}\label{sec:bifurcation}

We prove Theorem \ref{thm:dirichlet} and Theorem \ref{thm:neumann} by separate applications of the
Crandall-Rabinowitz theorem \cite{CR}. We verify the kernel, range, and transversality conditions in the respective target spaces and derive the branch expansions.

For a fixed radial state, let $\lambda_*$ be the root in Proposition \ref{prop:multipliers} and set
\begin{equation*}
  T_*=\frac{2\pi}{\sqrt{\lambda_*}},\qquad
 e_1(s)=\cos(2\pi s).
\end{equation*}
For amplitude normalization, choose the closed complement
\begin{equation*}
  X_1=\left\{w\in X:2\int_0^1w(s)e_1(s)\dd s=0\right\},
 \qquad X=\spanop\{e_1\}\oplus X_1,
\end{equation*}
in both arguments.

\begin{proposition}\label{prop:critical-kernel-range}
Consider the Dirichlet-to-Neumann and Neumann-to-Dirichlet linearizations at the same radial solution $U$, with prescribed data $c_0=U(R)$ and $\kappa_0=U'(R)$, respectively. At the corresponding critical period $T_*$, we have
\begin{equation}\label{eq:kernel}
 \Ker H_D(T_*)=\Ker H_N(T_*)=\spanop\{e_1\}.
\end{equation}
The ranges are
\begin{equation}\label{eq:range}
 \begin{aligned}
 \Ran H_D(T_*)
   &=\left\{w\in Y:\int_0^1w(s)e_1(s)\dd s=0\right\},\\
 \Ran H_N(T_*)
   &=\left\{w\in X:\int_0^1w(s)e_1(s)\dd s=0\right\}.
 \end{aligned}
\end{equation}
\end{proposition}

\begin{proof}
We first determine the kernels. At $T=T_*$, we have $\lambda_k=(2\pi k/T_*)^2=k^2\lambda_*$. Proposition \ref{prop:multipliers} therefore gives $\sigma(\lambda_1)=\eta(\lambda_1)=0$ and $\sigma(\lambda_k)<0<\eta(\lambda_k)$ for every $k\geq2$. For $w\in X$, set
\begin{equation*}
  e_k(s)=\cos(2\pi ks),\qquad
 \widehat w_k=2\int_0^1w(s)e_k(s)\dd s,\qquad k\geq1.
\end{equation*}
The symmetry in Proposition \ref{prop:fredholm}, together with \eqref{eq:multiplier}, yields
\begin{equation*}
  \begin{aligned}
 \widehat{H_D(T_*)w}_k
 &=2\int_0^1w\,H_D(T_*)e_k\dd s
 =\sigma(\lambda_k)\widehat w_k,\\
 \widehat{H_N(T_*)w}_k
 &=2\int_0^1w\,H_N(T_*)e_k\dd s
 =\eta(\lambda_k)\widehat w_k.
 \end{aligned}
\end{equation*}
If $w$ belongs to either kernel, the nonzero multipliers for $k\geq2$ force $\widehat w_k=0$ for all such $k$. Since $w$ is even and has zero mean, its sine and constant coefficients also vanish. Uniqueness of Fourier coefficients then gives $w=\widehat w_1e_1$. Conversely, \eqref{eq:multiplier} gives $H_D(T_*)e_1=H_N(T_*)e_1=0$. This proves \eqref{eq:kernel}.

We next determine the ranges. Proposition \ref{prop:fredholm} states that both operators are Fredholm of index zero. Since their kernels are one-dimensional, their ranges are closed and have codimension one in $Y$ and $X$, respectively. For every $w\in X$, symmetry and \eqref{eq:kernel} give
\begin{equation*}
  \begin{aligned}
 \int_0^1(H_D(T_*)w)e_1\dd s
 &=\int_0^1w\,H_D(T_*)e_1\dd s=0,\\
 \int_0^1(H_N(T_*)w)e_1\dd s
 &=\int_0^1w\,H_N(T_*)e_1\dd s=0.
 \end{aligned}
\end{equation*}
Thus each range is contained in the corresponding hyperplane in \eqref{eq:range}. The functional $f\mapsto\int_0^1f e_1\dd s$ is continuous and nonzero on both $Y$ and $X$, since $\int_0^1e_1^2\dd s=1/2$. Hence each hyperplane also has codimension one. The inclusions are therefore equalities, proving \eqref{eq:range}.
\end{proof}

\subsection{Bifurcation with prescribed boundary value}
\label{subsec:bifurcation-dirichlet}

\begin{proof}[Proof of Theorem~\ref{thm:dirichlet}]
For the prescribed $R$ and $c_0\in I_R$, Proposition \ref{prop:radial-dirichlet} gives $U=U_D(\cdot;c_0)$. Set $\kappa=U_D'(R;c_0)$ and let $T_*=T_*^D$ be its critical period. Proposition \ref{prop:dirichlet} gives the smooth map
\begin{equation*}
  G_D(v,T)=\Pi\bigl(\mathcal B(v,T,\phi^D_{v,T})\bigr),
 \qquad G_D:\mathcal U_D\subset X\times(0,\infty)\longrightarrow Y,
\end{equation*}
with $G_D(0,T)=0$. By \eqref{eq:comparison-operator-factorization}, its linearization is
\begin{equation*}
   H_D(T)=BJ-\kappa\mathcal D_T:X\longrightarrow Y.
\end{equation*}
By Proposition~\ref{prop:fredholm}, $H_D(T)$ is Fredholm of
index zero for every $T>0$. At $T=T_*$, its kernel and range
are given by Proposition~\ref{prop:critical-kernel-range}.

The first multiplier $\sigma(\lambda)=B-\kappa d(\lambda)$ gives
\begin{equation}\label{eq:comparison-transversality}
 \left.\frac{\mathrm d}{\mathrm dT}
       \sigma(4\pi^2/T^2)\right|_{T=T_*}
 =\frac{8\pi^2\kappa}{T_*^3}d'(\lambda_*)>0.
\end{equation}
Hence $D_TD_vG_D(0,T_*)e_1$ is a nonzero multiple of $e_1$, and the range characterization in $Y$ gives
\begin{equation*}
   D_TD_vG_D(0,T_*)e_1\notin\Ran H_D(T_*).
\end{equation*}
The Crandall-Rabinowitz theorem applied locally to $G_D$, with complement $X_1$, now gives a smooth curve
\begin{equation*}
  v^D_\eps=\eps(e_1+\zeta^D_\eps),\qquad
 \zeta^D_\eps\in X_1,\quad\zeta^D_0=0,\qquad T^D_0=T_*,
\end{equation*}
of zeros of $G_D$, containing every nearby nontrivial zero. The complement gives \eqref{eq:amplitude-D}, and smoothness gives \eqref{eq:leading-D}.

The auxiliary solution $u^D_\eps$ on $\Omega_{v^D_\eps,T^D_\eps}$ has boundary value $c_0$ and,
since $G_D=0$, constant normal derivative
\begin{equation*}
  \kappa^D_\eps=\kappa_D(v^D_\eps,T^D_\eps),
 \qquad\kappa^D_0=\kappa.
\end{equation*}
The pullback and $\kappa^D_\eps$ are smooth in $\eps$. Convergence to $U>0$ and $\kappa>0$ preserves positivity; periodicity gives boundedness. The nonzero first coefficient makes the domains noncylindrical for $\eps\ne0$.

Since $\kappa_D(0,T)=\kappa$ is independent of $T$, its first variation is determined by $w=e_1$. With $\psi_{D,1}$ from Proposition \ref{prop:shape-dirichlet} at $T=T_*$, we obtain
\begin{equation*}
   \left.\frac{\mathrm d\kappa^D_\eps}{\mathrm d\eps}\right|_{\eps=0}
 =\int_0^1\bigl(Be_1(s)+(\psi_{D,1})_r(R,s)\bigr)\dd s=0.
\end{equation*}
Both terms have zero mean, since $\psi_{D,1}$ has zero axial average for every $r$. Thus $\kappa^D_\eps=\kappa+O(\eps^2)$.

The translation $Sv(s)=v(s+1/2)$ preserves $X$ and $Y$ and satisfies $G_D(Sv,T)=SG_D(v,T)$. It reverses the first coefficient and preserves the mean normal derivative. Normalized local uniqueness therefore gives
\begin{equation*}
  v^D_{-\eps}=Sv^D_\eps,\qquad
 T^D_{-\eps}=T^D_\eps,\qquad
 \kappa^D_{-\eps}=\kappa^D_\eps.
\end{equation*}
Hence $(T^D)'_0=0$ and $T^D_\eps=T_*+O(\eps^2)$, proving \eqref{eq:secondorder-D}.
\end{proof}

\subsection{Bifurcation with prescribed normal derivative}
\label{subsec:bifurcation-neumann}

\begin{proof}[Proof of Theorem \ref{thm:main}]
Write $\kappa=\kappa_0$ for the prescribed normal derivative. Proposition \ref{prop:radial-profile} gives $U=U_N(\cdot;\kappa)$. Let $T_*=T_*^N$ be its critical period. By Proposition \ref{prop:neumann},
\begin{equation*}
   G_N(v,T)=\Pi\bigl(\phi^N_{v,T}(R,\cdot)\bigr),
 \qquad G_N:\mathcal U_N\subset X\times(0,\infty)\longrightarrow X,
\end{equation*}
is smooth near $(0,T_*)$ and satisfies $G_N(0,T)=0$. By
\eqref{eq:comparison-operator-factorization}, its linearization is
\begin{equation*}
  H_N(T)=\kappa I_X-B\mathcal D_T^{-1}J.
\end{equation*}
This is a compact perturbation of $\kappa I_X$, since $J$ is compact and $\mathcal D_T^{-1}:Y\to X$ is bounded. Proposition \ref{prop:critical-kernel-range} identifies its one-dimensional kernel and codimension-one range at $T_*$.

Differentiating the first multiplier and using \eqref{eq:dprime}, we obtain
\begin{equation}\label{eq:transverse}
 \left.\frac{\mathrm d}{\mathrm dT}
        \eta(4\pi^2/T^2)\right|_{T=T_*}
 =-\frac{8\pi^2 B d'(\lambda_*)}
          {T_*^3d(\lambda_*)^2}<0.
\end{equation}
Thus $D_TD_vG_N(0,T_*)e_1$ is a nonzero multiple of $e_1$, and \eqref{eq:range} gives transversality in $X$:
\begin{equation*}
   D_TD_vG_N(0,T_*)e_1\notin\Ran H_N(T_*).
\end{equation*}

The Crandall-Rabinowitz theorem applied locally to $G_N$, with complement $X_1$, gives
a smooth curve
\begin{equation*}
   v^N_\eps=\eps(e_1+\zeta^N_\eps),\qquad
 \zeta^N_\eps\in X_1,\quad\zeta^N_0=0,\qquad T^N_0=T_*,
\end{equation*}
of zeros of $G_N$, containing every nearby nontrivial zero. Since $2\int_0^1e_1^2\dd s=1$, the complement gives \eqref{eq:amplitude}, and smoothness gives \eqref{eq:leading}.

The auxiliary solution $u^N_\eps$ on $\Omega_{v^N_\eps,T^N_\eps}$ has normal derivative $\kappa$ and, since $G_N=0$, constant boundary value
\begin{equation*}
   c^N_\eps=c_N(v^N_\eps,T^N_\eps),\qquad c^N_0=U(R).
\end{equation*}
The pullback and $c^N_\eps$ are smooth in $\eps$. Convergence to $U>0$ preserves positivity; periodicity gives boundedness. The nonzero first coefficient makes the domains noncylindrical for $\eps\ne0$.

Since $c_N(0,T)=U(R)$ is independent of $T$, its variation along the curve comes from $v'_0=e_1$. With $\psi_{N,1}$ as in Proposition \ref{prop:shape} at $T=T_*$, the zero-mean property gives
\begin{equation*}
   \left.\frac{\mathrm d c^N_\eps}{\mathrm d\eps}\right|_{\eps=0}
 =\int_0^1\bigl(\kappa e_1(s)+\psi_{N,1}(R,s)\bigr)\dd s=0.
\end{equation*}
Hence $c^N_\eps=U(R)+O(\eps^2)$.

The half-period translation $Sv(s)=v(s+1/2)$ preserves $X$, satisfies $G_N(Sv,T)=SG_N(v,T)$, and reverses the first cosine coefficient. Normalized local uniqueness and invariance of the mean under translation yield
\begin{equation*}
  v^N_{-\eps}=Sv^N_\eps,\qquad
 T^N_{-\eps}=T^N_\eps,\qquad c^N_{-\eps}=c^N_\eps.
\end{equation*}
Thus $(T^N)'_0=0$ and $T^N_\eps=T_*+O(\eps^2)$, proving
\eqref{eq:secondorder}.
\end{proof}

\begin{remark}\label{rem:periods}
Fix the Dirichlet-to-Neumann or Neumann-to-Dirichlet formulation and its radial solution $U$, and let $T_*$ be the corresponding first critical period. By Proposition \ref{prop:multipliers}, the $j$th multiplier vanishes precisely when
\begin{equation*}
 \left(\frac{2\pi j}{T}\right)^2=\lambda_*
 \quad\Longleftrightarrow\quad T=jT_*,\qquad j\geq1.
\end{equation*}
At this period, the kernel is spanned by $\cos(2\pi js)$, and the nonzero derivative of this multiplier with respect to $T$ gives transversality.

Write $(v_\eps,T_\eps)$ for the branch from $(0,T_*)$, normalized so that its first cosine coefficient is $\eps$. For each fixed $j\geq1$, set
\begin{equation*}
  \widetilde v_\eps(s)=v_\eps(js),\qquad
 \widetilde T_\eps=jT_\eps.
\end{equation*}
These pairs describe the same physical domain, since
\begin{equation*}
  \widetilde v_\eps\!\left(\frac{z}{\widetilde T_\eps}\right)
 =v_\eps\!\left(\frac{jz}{jT_\eps}\right)
 =v_\eps\!\left(\frac{z}{T_\eps}\right).
\end{equation*}
The longer period cell contains $j$ copies of the original periodic solution. The $j$th cosine coefficient of $\widetilde v_\eps$ is still $\eps$, so normalized local uniqueness identifies this repeated family with the local nontrivial branch at $(0,jT_*)$ in the stated symmetry class.
\end{remark}

\begin{remark}\label{rem:direction}
For the first-mode branches, the half-period translation $s\mapsto s+1/2$ preserves the problem and changes the normalized amplitude from $\eps$ to $-\eps$. Local uniqueness therefore gives
\begin{equation*}
  T^i_{-\eps}=T^i_\eps,\qquad
 \left.\frac{\mathrm dT^i_\eps}{\mathrm d\eps}\right|_{\eps=0}=0,
 \qquad i=D,N.
\end{equation*}
Thus the vanishing period derivatives follow from this symmetry and uniqueness. The undetermined boundary constants $\kappa^D_\eps$ and $c^N_\eps$ also have zero first derivatives: their variations are the averages of the corresponding boundary variations, which have zero mean.

The opposite signs in \eqref{eq:comparison-transversality} and \eqref{eq:transverse} describe how the linearized multipliers cross zero as $T$ varies. They do not determine whether the bifurcating periods $T^i_\eps$ increase or decrease from $T^i_0$. The sign of the quadratic term in $T^i_\eps$, and the stability of the bifurcating solutions, require further analysis.
\end{remark}

\section{Applications and scope of the assumptions}\label{sec:examples}

In this section, we apply our main theorems to semilinear equations, mean curvature equations, and regularized or mixed power-law diffusion.

In the applications below, fix $m\geq1$, $R>0$ and a slope
$\kappa>0$ in the stated range. We take $\kappa_0=\kappa$ and
$c_0=C_R(\kappa)=U_N(R;\kappa)$.
Then $U_D(\cdot;c_0)=U_N(\cdot;\kappa_0)$, and Theorems \ref{thm:dirichlet} and \ref{thm:neumann} give the boundary conditions
\begin{equation}\label{eq:application-boundary-data}
\begin{aligned}
\text{(D)}\quad&
 \begin{cases}
 u^D_\eps=c_0&\text{on }\partial\Omega^D_\eps,\\
 \partial_\nu u^D_\eps=\kappa^D_\eps&\text{on }\partial\Omega^D_\eps;
 \end{cases}\\[6pt]
\text{(N)}\quad&
 \begin{cases}
 \partial_\nu u^N_\eps=\kappa_0 &\text{on }\partial\Omega^N_\eps,\\
 u^N_\eps=c^N_\eps&\text{on }\partial\Omega^N_\eps.
 \end{cases}
\end{aligned}
\end{equation}
Here $\kappa^D_\eps$ and $c^N_\eps$ are positive constants, $\kappa^D_0=\kappa_0$ and $c^N_0=c_0$. For small nonzero $\eps$, both families consist of positive bounded periodic solutions on noncylindrical domains, with the same base state and critical period. Alternatively, under the global assumptions one may prescribe $c_0\in(0,c_R^*)$ and apply Proposition \ref{prop:radial-dirichlet}
and Theorem \ref{thm:dirichlet}. The resulting boundary slope at bifurcation is $\kappa^D_0=U_D'(R;c_0)$.

\subsection{Semilinear equations with increasing reactions}

We consider a polynomial family of arbitrary degree and two reactions with electrostatic interpretations. The hyperbolic-sine reaction occurs in the classical
Poisson--Boltzmann equation for symmetric electrolytes
\cite[equation~(12)]{BAO}. The exponential reaction is related to the stationary Vlasov-Poisson-Boltzmann system studied by Duan, Yang and Zhu \cite[Section 1]{DYZ}. Their normalized equation $-\Delta\Phi+e^\Phi=\rho_0$ reduces to $\Delta\Phi=e^\Phi-1$ for the uniform background density $\rho_0\equiv1$. The positive parameters $\beta$ and $\omega$ below allow rescaling of the potential and spatial variables.

\begin{corollary}\label{cor:semilinear-reactions}
For every $m\geq1$, $R>0$ and $\kappa>0$, the equation
\begin{equation*}
  \Delta u=F(u)
\end{equation*}
admits Dirichlet-to-Neumann and Neumann-to-Dirichlet bifurcating families with the boundary conditions
\eqref{eq:application-boundary-data}, where $c_0=U_N(R;\kappa)$, for each of the reactions
\begin{equation}\label{eq:reaction-examples}
\begin{aligned}
 F(u)&=\beta u+\sum_{j=2}^{J}\gamma_j u^j,
 &&J\geq2,\quad\beta>0,\quad\gamma_j\geq0,\\
 F(u)&=\beta\sinh(\omega u),
 &&\beta>0,\quad\omega>0,\\
 F(u)&=\beta(e^{\omega u}-1),
 &&\beta>0,\quad\omega>0.
\end{aligned}
\end{equation}
Here $J$ is an integer. The Dirichlet family also exists for every independently prescribed height $c_0>0$.
\end{corollary}
\begin{proof}
Take $\rho=1$. The reactions are smooth, vanish at zero and satisfy, for $u\geq0$,
\begin{equation*}
  \begin{aligned}
 F'(u)&=\beta+\sum_{j=2}^{J}j\gamma_j u^{j-1}\geq\beta,\\
 F'(u)&=\beta\omega\cosh(\omega u)\geq\beta\omega,\\
 F'(u)&=\beta\omega e^{\omega u}\geq\beta\omega.
 \end{aligned}
\end{equation*}
Thus \ref{hyp:flux}-\ref{hyp:reaction} hold. Since $g(t)=t\to\infty$, Proposition \ref{prop:radial-dirichlet} gives $c_R^*=\infty$. Apply Theorems \ref{thm:dirichlet} and \ref{thm:neumann}.
\end{proof}

\begin{remark}[Relation to semilinear bifurcation results]
\label{rem:semilinear-literature}
For fixed $c_0>0$, set $v=c_0-u$ and $f_{c_0}(t)=F(c_0-t)$. The Dirichlet construction then becomes
\begin{equation*}
  \begin{cases}
  \Delta v+f_{c_0}(v)=0&\text{in }\Omega,\\
  v=0,\quad\partial_\nu v=\text{constant}&\text{on }\partial\Omega.
 \end{cases}
\end{equation*}
The radial solution $V=c_0-U$ is positive in $B_R^m$ and has $\partial_\nu V=-\kappa\ne0$. Its Dirichlet linearization $\Delta-F'(U)$ has trivial kernel by the energy identity, since $F'(U)>0$. Rescaling the radius to one replaces the reaction by $R^2F(c_0-t)$, so Assumptions 1 and 2 of Ruiz, Sicbaldi and Wu \cite{RSW} hold. The existence of the fixed-Dirichlet semilinear bifurcation is consequently covered by their Theorem 1.1. That theorem allows the constant normal derivative to vary along the branch and does not directly yield a branch with a prescribed normal derivative.

Earlier related constructions concern the first Dirichlet eigenfunction in Schlenk and Sicbaldi \cite{SS} and the torsion problem $-\Delta v=1$ in Fall, Minlend and Weth \cite{FMW}.
\end{remark}

\begin{remark}
No dimension-dependent upper bound on the polynomial degree is required. Each reaction in \eqref{eq:reaction-examples} also satisfies the reaction hypothesis of the following corollaries.
\end{remark}

\subsection{Mean curvature and regularized power fluxes}

For the mean curvature equation in Corollary \ref{cor:capillary}, the scalar flux and the coefficients of its linearization are
\begin{equation*}
 g(t)=\frac{t}{\sqrt{1+t^2}},\qquad
 a(r)=(1+p(r)^2)^{-3/2},\qquad
 b(r)=(1+p(r)^2)^{-1/2}.
\end{equation*}
The radial profile satisfies $0\leq p\leq\kappa$, and hence
\begin{equation*}
 a(r)\geq(1+\kappa^2)^{-3/2},\qquad
 b(r)\geq(1+\kappa^2)^{-1/2}\qquad(0\leq r\leq R).
\end{equation*}
These bounds give uniform ellipticity near the radial profile.

\begin{remark}
Independent Dirichlet data range over $(0,c_R^*)$, with finite $c_R^*$ by Remark \ref{rem:dirichlet-height-range}; the matched height is $c_0=C_R(\kappa)$. For the Neumann problem, the shooting construction reaches $g(\kappa)<1$ within the smooth range of the inverse flux, so Corollary \ref{cor:capillary} permits every finite prescribed slope.
\end{remark}

\begin{remark}
\label{rem:capillary-strip}
For $m=1$, $R=1$ and $F(u)=\beta u$, the fixed-Neumann construction recovers the setting of Lian and Sicbaldi \cite[Theorem 1.1]{LS}.
\end{remark}

For regularized power fluxes, let $\ell$ denote the exponent and retain $p=U'$ for the radial slope. These fluxes arise from the smooth energy density
\begin{equation*}
  \Phi_{\delta,\ell}(\xi)=\frac1\ell
                 (\delta+\abs{\xi}^2)^{\ell/2},\qquad
 \nabla_\xi\Phi_{\delta,\ell}(\xi)
       =(\delta+\abs{\xi}^2)^{(\ell-2)/2}\xi.
\end{equation*}
For $1\leq\ell<2$, this density is used, up to an additive constant, in the regularized $\ell$-Dirichlet energies studied by Bartels, Diening and Nochetto \cite[Sections 1 and 3]{BDN}, with $\delta=\eps^2$ in their notation.
This family includes the graph area density when $\delta=1$, $\ell=1$, and the Dirichlet energy density, up to an additive constant, when $\ell=2$. For $\ell>1$, the parameter $\delta>0$ regularizes the power-law flux at zero gradient.

\begin{corollary}\label{cor:regularized-power}
Assume \ref{hyp:reaction}, $\delta>0$ and $\ell\geq1$. For every $m\geq1$, $R>0$ and $\kappa>0$, the equation
\begin{equation*}
   \Div\left((\delta+\abs{\nabla u}^2)^{(\ell-2)/2}
                    \nabla u\right)=F(u)
\end{equation*}
admits both bifurcating families with \eqref{eq:application-boundary-data}.
\end{corollary}
\begin{proof}
The smooth positive function
$\rho_\delta(t)=(\delta+t)^{(\ell-2)/2}$ satisfies
\begin{equation*}
   \rho_\delta(t)+2t\rho_\delta'(t)
   =(\delta+t)^{(\ell-4)/2}
                       \bigl(\delta+(\ell-1)t\bigr)>0.
\end{equation*}
Hence \ref{hyp:flux} holds, including $\ell=1$, where the radial eigenvalue is $\delta(\delta+t)^{-3/2}>0$ for finite $t$. Apply Theorems \ref{thm:dirichlet} and \ref{thm:neumann}.
\end{proof}

\begin{remark}
The choice $\delta=1$, $\ell=1$ recovers mean curvature. For $\ell>1$, the flux $g(t)=t(\delta+t^2)^{(\ell-2)/2}$ tends to infinity, so the Dirichlet family exists for every independently prescribed $c_0>0$. For $\ell=1$, the flux is bounded and the admissible range is $0<c_0<c_R^*$. The corollary keeps $\delta>0$ fixed and gives no uniform estimates as $\delta\downarrow0$.
\end{remark}

The same argument applies to polynomial fluxes; for related stationary problems involving sums of $p$- and $q$-Laplacians, see Cherfils and Il'yasov \cite{CI}.

\begin{corollary}[Polynomial fluxes]\label{cor:mixed-even-powers}
Assume \ref{hyp:reaction}. Let $M\geq1$ be an integer, $a_0>0$ and $a_j\geq0$ for $1\leq j\leq M$. For every $m\geq1$, $R>0$ and $\kappa>0$, the equation
\begin{equation*}
  \Div\left(\left(a_0+\sum_{j=1}^{M}a_j\abs{\nabla u}^{2j}\right)
                 \nabla u\right)=F(u)
\end{equation*}
admits Dirichlet-to-Neumann and Neumann-to-Dirichlet bifurcating families with \eqref{eq:application-boundary-data}. The Dirichlet family also exists for every independently prescribed height $c_0>0$.
\end{corollary}

\begin{proof}
The polynomial $\rho(t)=a_0+\sum_{j=1}^{M}a_jt^j$ satisfies
\begin{equation*}
 \rho(t)\geq a_0,\qquad
 \rho(t)+2t\rho'(t)=a_0+\sum_{j=1}^{M}(2j+1)a_jt^j\geq a_0
 \quad(t\geq0).
\end{equation*}
Thus \ref{hyp:flux} holds. Since $g(t)=t\rho(t^2)\geq a_0t\to\infty$, Proposition \ref{prop:radial-dirichlet} gives $c_R^*=\infty$; Theorems \ref{thm:dirichlet} and \ref{thm:neumann} yield the conclusions.
\end{proof}

\subsection{The spacelike mean curvature equation}

The spacelike mean curvature flux $\xi/\sqrt{1-\abs{\xi}^2}$ is defined for $\abs{\xi}<1$; see \cite{BI}. We apply the main theorems after extending the flux outside the gradient range of the radial solution.

\begin{corollary}\label{cor:spacelike}
Assume \ref{hyp:reaction}. For every $m\geq1$, $R>0$, and $0<\kappa<1$, there is a unique positive smooth solution of the form $u(x,z)=U(|x|)$ to
\begin{equation*}
   \Div\left(\frac{\nabla u}{\sqrt{1-\abs{\nabla u}^2}}\right)
       =F(u),\qquad U'(R)=\kappa,
 \qquad \abs{\nabla u}<1
\end{equation*}
on the straight cylinder. Both bifurcating families with \eqref{eq:application-boundary-data} exist and satisfy $\norm{\nabla u^D_\eps}_{L^\infty}<1$ and $\norm{\nabla u^N_\eps}_{L^\infty}<1$ for sufficiently small $\eps$.
\end{corollary}

\begin{proof}
For $\rho(t)=(1-t)^{-1/2}$, we have
\begin{equation*}
   g'(\sqrt t)=\rho(t)+2t\rho'(t)
 =(1-t)^{-3/2}>0,\qquad 0\leq t<1.
\end{equation*}
To preserve ellipticity, we extend $g'(\sqrt t)$ from a compact subinterval of $[0,1)$ as a smooth positive function and recover the flux by integration.

Choose $\kappa<K_0<K_1<1$ and a smooth cutoff function $\chi:[0,\infty)\to[0,1]$ such that $\chi=1$ on $[0,K_0^2]$ and $\chi=0$ on $[K_1^2,\infty)$. Define
\begin{equation*}
   H(t)=
 \begin{cases}
 \chi(t)(1-t)^{-3/2}+1-\chi(t),&0\leq t<1,\\
 1,&t\geq1.
 \end{cases}
\end{equation*}
Since $K_1<1$, the function $H$ is smooth and strictly positive on $[0,\infty)$, and agrees with $g'(\sqrt t)$ on $[0,K_0^2]$.

We now define
\begin{equation*}
   \widetilde g(s):=\int_0^s H(\zeta^2)\dd\zeta
 =s\int_0^1 H(s^2\tau^2)\dd\tau.
\end{equation*}
To write the extended flux in the form $\widetilde g(s)=s\widetilde\rho(s^2)$, set
\begin{equation*}
   \widetilde\rho(t):=\int_0^1 H(t\tau^2)\dd\tau.
\end{equation*}
Clearly, $\widetilde\rho\in C^\infty([0,\infty))$ and $\widetilde\rho>0$. Differentiating $\widetilde g(s)=s\widetilde\rho(s^2)$ gives
\begin{equation*}
   \widetilde\rho(s^2)+2s^2\widetilde\rho'(s^2)
 =\widetilde g'(s)=H(s^2)>0.
\end{equation*}
Thus $\widetilde\rho$ satisfies \ref{hyp:flux}. Moreover, for $0\leq s\leq K_0$,
\begin{equation*}
   \widetilde g(s)
 =\int_0^s(1-\zeta^2)^{-3/2}\dd\zeta
 =\frac{s}{\sqrt{1-s^2}}=g(s).
\end{equation*}
Consequently, the extended flux $\widetilde{\A}(\xi)=\widetilde\rho(|\xi|^2)\xi$ agrees with the original flux whenever $|\xi|\leq K_0$.

By Proposition \ref{prop:radial-profile}, the extended equation admits a unique positive smooth radial solution $U$ with $U'(R)=\kappa$. Since $U'$ is increasing,
\begin{equation*}
   0\leq U'(r)\leq U'(R)=\kappa<K_0,
 \qquad 0\leq r\leq R,
\end{equation*}
so $U$ also solves the original equation. Conversely, for any positive smooth radial solution of the original equation with boundary slope $\kappa$, the arguments leading to \eqref{eq:radial-flux-bounds} and
\eqref{eq:radial-convexity} remain valid, since $g'(s)>0$ for $|s|<1$. Hence its radial derivative is positive and increasing on $(0,R]$, and is therefore bounded above by $\kappa$. Such a solution also solves the extended equation, which proves radial uniqueness.

We finally apply Theorem \ref{thm:dirichlet} with $c_0=U(R)$ and Theorem \ref{thm:neumann} with $\kappa_0=\kappa$ to the extended equation. Both families bifurcate from the same radial solution $U$. For $i=D,N$, the pulled-back solutions satisfy
\begin{equation*}
   \phi_\eps^i
 =u_\eps^i\circ\Theta_{v_\eps^i,T_\eps^i}
 \longrightarrow U
 \quad\text{in }C^{2,\alpha}(\overline{\D_R}).
\end{equation*}
Since $v_\eps^i\to0$ and $T_\eps^i\to T_*$, the gradient transformation formula \eqref{eq:transformed-gradient} gives
\begin{equation*}
   (\nabla_{x,z}u_\eps^i)\circ\Theta_{v_\eps^i,T_\eps^i}
 =Q_{v_\eps^i,T_\eps^i}^{-t}\nabla_{y,s}\phi_\eps^i
 \longrightarrow(\nabla_yU,0)
\end{equation*}
uniformly on $\overline{\D_R}$. Since $\norm{\nabla_yU}_\infty=\kappa<K_0$, it follows that
\begin{equation*}
   \norm{\nabla u_\eps^i}_{L^\infty(\Omega_\eps^i)}
 <K_0<1
\end{equation*}
for all sufficiently small $\eps$. Thus both bifurcating families solve the original spacelike mean curvature equation. Finally, the original and extended fluxes agree in a neighborhood of the gradient range of $U$, so their linearizations at $U$ coincide. In particular, the first critical period is independent of the extension.
\end{proof}

\begin{remark}
The extension argument in Corollary \ref{cor:spacelike} applies more generally to any isotropic flux $\A(\xi)=\rho(|\xi|^2)\xi$ defined for $|\xi|<S$, where $S>0$, provided that $\rho\in C^\infty([0,S^2))$ and
\begin{equation*}
   \rho(t)>0,\qquad \rho(t)+2t\rho'(t)>0,
 \qquad 0\leq t<S^2.
\end{equation*}
Indeed, for any prescribed slope $0<\kappa<S$, choose $\kappa<K_0<S$ and extend the positive function $g'(\sqrt t)$ from $[0,K_0^2]$ to $[0,\infty)$ as in the preceding proof. Under \ref{hyp:reaction}, both bifurcating families then exist and satisfy $|\nabla u_\eps^i|<S$, $i=D,N$, for sufficiently small $\eps$.
\end{remark}

\medskip

\noindent\textbf{Conflict of interest statement} All authors declare that they have no conflicts of interest.

\noindent\textbf{Statement of ethics} An ethics statement is not applicable because this study is based exclusively on published literature.

\noindent\textbf{Funding} This research has been financially supported by the Project PID2023-150727NB-I00 funded by MCIN/AEI /10.13039/501100011033.

\noindent\textbf{Data availability statement} Data sharing not applicable to this article as no datasets were generated or analysed during the current study.

\noindent\textbf{Declaration of AI assistance}
This project grew out of my earlier work on bifurcation for an overdetermined capillary problem in a strip \cite{LS}, during which I had many discussions with ChatGPT (OpenAI). In the present work, I used AI to modify technical details of the proofs and identify possible applications. I take full responsibility for all mathematical results and proofs.


\begin{thebibliography}{99}

\bibitem{BDN}
S.~Bartels, L.~Diening and R.~H.~Nochetto,
Unconditional stability of semi-implicit discretizations of singular flows,
\emph{SIAM J. Numer. Anal.} \textbf{56} (2018), no.~3, 1896--1914.
\href{https://doi.org/10.1137/17M1159166}
{doi:10.1137/17M1159166}.

\bibitem{BCN}
H.~Berestycki, L.~A.~Caffarelli and L.~Nirenberg,
Monotonicity for elliptic equations in unbounded Lipschitz domains,
\emph{Comm. Pure Appl. Math.} \textbf{50} (1997), no.~11, 1089--1111.
\href{https://doi.org/10.1002/(SICI)1097-0312(199711)50:11<1089::AID-CPA2>3.0.CO;2-6}
{doi:10.1002/(SICI)1097-0312(199711)50:11<1089::AID-CPA2>3.0.CO;2-6}.

\bibitem{BI}
D.~Bonheure and A.~Iacopetti,
A sharp gradient estimate and $W^{2,q}$ regularity for the prescribed
mean curvature equation in the Lorentz--Minkowski space,
\emph{Arch. Ration. Mech. Anal.} \textbf{247} (2023),
Paper No.~87.
\href{https://doi.org/10.1007/s00205-023-01910-8}
{doi:10.1007/s00205-023-01910-8}.

\bibitem{BAO}
I.~Borukhov, D.~Andelman and H.~Orland,
Adsorption of large ions from an electrolyte solution:
a modified Poisson--Boltzmann equation,
\emph{Electrochim. Acta} \textbf{46} (2000), nos.~2--3, 221--229.
\href{https://doi.org/10.1016/S0013-4686(00)00576-4}
{doi:10.1016/S0013-4686(00)00576-4}.

\bibitem{CGS}
L.~Caffarelli, N.~Garofalo and F.~Seg\`ala,
A gradient bound for entire solutions of quasi-linear equations and its consequences,
\emph{Comm. Pure Appl. Math.} \textbf{47} (1994), no.~11, 1457--1473.
\href{https://doi.org/10.1002/cpa.3160471103}
{doi:10.1002/cpa.3160471103}.

\bibitem{CWZ}
D.~Cao, J.~Wei and W.~Zhan,
Symmetry in Serrin-type overdetermined problems,
arXiv:2506.02423, 2025.
\url{https://arxiv.org/abs/2506.02423}.

\bibitem{CI}
L.~Cherfils and Y.~Il'yasov,
On the stationary solutions of generalized reaction diffusion equations
with $p\&q$-Laplacian,
\emph{Commun. Pure Appl. Anal.} \textbf{4} (2005), no.~1, 9--22.
\href{https://doi.org/10.3934/cpaa.2005.4.9}
{doi:10.3934/cpaa.2005.4.9}.

\bibitem{CR}
M.~G.~Crandall and P.~H.~Rabinowitz,
Bifurcation from simple eigenvalues,
\emph{J. Funct. Anal.} \textbf{8} (1971), no.~2, 321--340.
\href{https://doi.org/10.1016/0022-1236(71)90015-2}
{doi:10.1016/0022-1236(71)90015-2}.

\bibitem{DYZ}
R.~Duan, T.~Yang and C.~Zhu,
Existence of stationary solutions to the Vlasov--Poisson--Boltzmann system,
\emph{J. Math. Anal. Appl.} \textbf{327} (2007), no.~1, 425--434.
\href{https://doi.org/10.1016/j.jmaa.2006.04.047}
{doi:10.1016/j.jmaa.2006.04.047}.

\bibitem{FMW}
M.~M.~Fall, I.~A.~Minlend and T.~Weth,
Unbounded periodic solutions to Serrin's overdetermined boundary value problem,
\emph{Arch. Ration. Mech. Anal.} \textbf{223} (2017), no.~2, 737--759.
\href{https://doi.org/10.1007/s00205-016-1044-5}
{doi:10.1007/s00205-016-1044-5}.

\bibitem{GT}
D.~Gilbarg and N.~S.~Trudinger,
\emph{Elliptic Partial Differential Equations of Second Order},
Classics in Mathematics, Springer-Verlag, Berlin, 2001.
Reprint of the 1998 edition.
\href{https://doi.org/10.1007/978-3-642-61798-0}
{doi:10.1007/978-3-642-61798-0}.

\bibitem{LS}
Y.~Lian and P.~Sicbaldi,
Bifurcation of overdetermined capillary problems in a strip domain,
arXiv:2606.19885, 2026.
\url{https://arxiv.org/abs/2606.19885}.

\bibitem{RSW}
D.~Ruiz, P.~Sicbaldi and J.~Wu,
Overdetermined elliptic problems in onduloid-type domains with general nonlinearities,
\emph{J. Funct. Anal.} \textbf{283} (2022), no.~12, Paper No.~109705, 26 pp.
\href{https://doi.org/10.1016/j.jfa.2022.109705}
{doi:10.1016/j.jfa.2022.109705}.

\bibitem{SS}
F.~Schlenk and P.~Sicbaldi,
Bifurcating extremal domains for the first eigenvalue of the Laplacian,
\emph{Adv. Math.} \textbf{229} (2012), no.~1, 602--632.
\href{https://doi.org/10.1016/j.aim.2011.10.001}
{doi:10.1016/j.aim.2011.10.001}.

\bibitem{Serrin}
J.~Serrin,
A symmetry problem in potential theory,
\emph{Arch. Rational Mech. Anal.} \textbf{43} (1971), 304--318.
\href{https://doi.org/10.1007/BF00250468}{doi:10.1007/BF00250468}.

\bibitem{Sicbaldi}
P.~Sicbaldi,
New extremal domains for the first eigenvalue of the Laplacian in flat tori,
\emph{Calc. Var. Partial Differential Equations} \textbf{37} (2010),
no.~3--4, 329--344.
\href{https://doi.org/10.1007/s00526-009-0264-z}
{doi:10.1007/s00526-009-0264-z}.

\end{thebibliography}
\end{document}